\documentclass[final,1p]{elsarticle}

\usepackage{amssymb,latexsym,amsmath,amsthm}
\biboptions{numbers,sort&compress}
\usepackage[colorlinks,linkcolor=blue, anchorcolor=blue, citecolor=blue]{hyperref}
\usepackage{bm,color,caption,cases}
\usepackage{multirow}
\usepackage{verbatim}
\usepackage{enumitem}
\usepackage{empheq}
\usepackage{lipsum}
\usepackage{tabularx,booktabs,enumerate}
\usepackage{stmaryrd}
\usepackage{algorithm}
\usepackage{algpseudocode}
\allowdisplaybreaks[3]
\numberwithin{equation}{section}

\newcommand{\mrm}{\mathrm}

\newcommand{\mal}{\mathcal}
\newcommand{\mbb}{\mathbb}

\renewcommand{\Re}{\operatorname{Re}}
\renewcommand{\Im}{\operatorname{Im}}
\newtheorem{theorem}{Theorem}[section]
\newtheorem{lemma}[theorem]{Lemma}

\theoremstyle{definition}

\newtheorem{example}[theorem]{Example}

\theoremstyle{remark}
\newtheorem{remark}{Remark}
\begin{document}
	\begin{frontmatter}
		\title{A variable-step linear relaxation compact difference scheme for the Schr\"{o}dinger--Poisson system and its optimal error estimates}
			
		\author[OUC]{Yifan Lin}\ead{linyf@stu.ouc.edu.cn}
		  \author[OUC,LMS]{Hongfei Fu\corref{Fu}} \ead{fhf@ouc.edu.cn}
			
		\address[OUC]{School of Mathematical Sciences, Ocean University of China, Qingdao, Shandong 266100, China}
		\address[LMS]{Laboratory of Marine Mathematics, Ocean University of China, Qingdao, Shandong 266100, China}
		\cortext[Fu]{Corresponding author.}
			
  \begin{abstract} This paper develops a novel linear, fully decoupled, and structure-preserving relaxation high-order finite difference scheme with variable time steps for the two-dimensional Schr\"{o}dinger–Poisson system. The scheme combines a fourth-order compact difference discretization in space with a staggered temporal discretization framework. Following Besse's relaxation approach, an auxiliary particle density variable $\psi(x,t)=|u|^2$ is introduced; however, different from Besse's temporal discretization strategy, we update the relaxation variable through an equivalent evolution equation derived from the intrinsic structure of the Schr\"{o}dinger–Poisson system itself. Consequently, the entire system can also be computed sequentially and decoupled, requiring only the solution of two linear systems at each time level. We establish the unique solvability of the proposed linear relaxation compact difference (LRCD) scheme, along with its discrete mass conservation and density compatibility. The main theoretical contribution is a rigorous convergence analysis on nonuniform temporal grids, establishing optimal-order error bounds of $\mal{O}(\tau^2+h^4)$ in the discrete $H^1$- and $L^{\infty}$-norms. Most importantly, these error estimates are obtained without imposing any coupling condition between the temporal and spatial mesh sizes. In particular, this seems to be the first \textit{unconditional} and \textit{optimal-order} error estimate in the maximum norm for the \textit{variable-step} relaxation-type methods in multiple space dimensions. Building on the proposed variable-step LRCD scheme, a reliable solution-variation-based adaptive time-stepping strategy is developed. Numerical experiments demonstrate the accuracy, efficiency, and structure-preserving performance of the proposed variable-step relaxation scheme.
\end{abstract}
			
   \end{frontmatter}

\section{Introduction}
The Schr\"{o}dinger–Poisson (SP) system describes the evolution of a quantum wave function under a self-consistent electrostatic potential. Originally introduced by Ruffini and Bonazzola \cite{Ruffini1969} in the context of self-gravitating boson stars, it has since become a prototypical system for studying strongly nonlinear coupled dispersive equations arising in many applications, including quantum mechanics \cite{CRZB2010}, semiconductor devices \cite{MRS1990, KGH2007}, plasma physics \cite{BVG1980, SE2006, SE2011}, optics and cosmology \cite{POM2020}. In this paper, we consider the following initial-boundary value problem, supplemented with homogeneous Dirichlet boundary conditions:
    \begin{subequations}\label{model:sp}
        \begin{empheq}[left=\empheqlbrace]{align}   
	  & \mrm{i}u_t + \lambda \Delta u -\phi u = 0,                 
			&& \qquad \text{in } \Omega \times (0, T], \label{model:sp:e1}\\
	& \Delta \phi = |u|^2,
			&& \qquad \text{in } \Omega\times (0, T], \label{model:sp:e2}\\
	& u(x, 0) = u_o(x),                                  
			&& \qquad \text{in } \Omega \times \{0\}, \label{model:sp:e3}\\
	& u(x,t) = 0, \quad \phi(x,t) = 0, 
    && \qquad \text{on }  \partial\Omega \times [0,T]. \label{model:sp:e4}
    \end{empheq}
   \end{subequations} 
Here, $u$ denotes the complex-valued wave function, $\phi$ denotes the real-valued Poisson potential induced by the particle density $|u|^2$, $\mrm{i}=\sqrt{-1}$, and the dispersion parameter $\lambda>0$ characterizes the strength of the kinetic contribution in the SP system. For simplicity, we take $\Omega=(0,L)^2\subset\mbb{R}^2$ as a square domain and denote the final time by $T > 0$. Compared with the classical nonlinear Schr\"{o}dinger equations (NLS), the SP system \eqref{model:sp} contains a nonlocal coupling: the nonlinear potential acting on $u$ is not prescribed explicitly as a local function of $|u|^2$, but is determined through the Poisson equation \eqref{model:sp:e2}. Up to now, there has been extensive research on numerical methods for the NLS equations and SP system, such as 
finite difference methods \cite{ZY2013, WKTW2026, JLS2026, NAD2025, MZ2014}, finite element methods \cite{BILZ1996, W2018, ZC2025, AKKM2023, LYY2026, MZW2023, YL2024}, pseudo-spectral methods \cite{ZD2011, WLL2018, BCL2006, JCC2014}, and discontinuous Galerkin methods \cite{YL2022, ZWZ2026}.

It should be particularly noted that the SP system possesses two important invariants, namely the mass conservation law
	\begin{equation}\label{model:conserveMass}
		\mal{M}(t) = \int_{\Omega} |u|^2 \mrm{d}x = \mal{M}(0), 
	\end{equation}
and the energy conservation law
	\begin{equation}\label{model:conserveEnergy} 
		\mal{E}(t)= \int_{\Omega}\Big( \frac{\lambda}{2}|\nabla u|^2 - \frac{1}{4}|\nabla \phi|^2 \Big) \mrm{d}x  =\int_{\Omega} \Big (\frac{\lambda}{2}|\nabla u|^2 + \frac{1}{4}\phi|u|^2\Big) \mrm{d}x = \mal{E}(0).
	\end{equation}
These intrinsic physical structures play a crucial role in the long-term dynamics of the model, and it is therefore highly desirable to design numerical schemes that inherit such properties. Classical conservative discretizations, such as fully implicit Crank--Nicolson-type methods, are able to inherit important invariants like \eqref{model:conserveMass} and \eqref{model:conserveEnergy} at the discrete level. However, the nonlinear coupling generally leads to nonlinear algebraic systems at each time level, which require iterative solvers and may result in considerable computational cost, especially for long-term simulations and multi-dimensional problems. To alleviate this difficulty, various highly efficient structure-preserving techniques have been developed, including the Lagrange multiplier approach \cite{GSM2023, GSM2025, CJYZ2026}, splitting methods \cite{Lubich2008,AKKT2017, CMTZ2017, FY2026}, the scalar auxiliary variable (SAV) approach \cite{FLM2021, GSYD2022, LDF2023}, and the predictor-corrector methods \cite{EZ2006, CWPW2022, Dong2011}. 
	
Among these approaches, relaxation-type methods introduced by Besse in \cite{BC1998,BC2004} for the NLS equations are particularly attractive since they can linearize the nonlinear interaction while retaining important physical properties at the discrete level. Unlike the classical fully-implicit method, this approach introduces an auxiliary relaxation variable and applies the Crank–Nicolson discretization on staggered temporal grids for both the primal and auxiliary variables. As a result, the nonlinear term in the NLS model is linearized, yielding a linearly implicit scheme that significantly reduces CPU time. However, the author only proves the convergence for the time-discrete scheme in \cite{BC2004}. 
And it was not until 2021 that Besse et al. \cite{BC2021} proved the second-order convergence of the relaxation-type time-discrete scheme originally developed in \cite{BC2004} for the cubic NLS equation. Subsequently, Zouraris \cite{ZG2023} established unconditional and optimal second-order error estimates for a fully discrete relaxation finite difference method applied to the one-dimensional NLS equation. This is the first time that the derivation of an error estimate, for a fully discrete method based on the relaxation scheme, is completely addressed. Later, Zhou et al. \cite{ZHOU2025} developed a relaxation-type compact finite difference scheme, and rigorously established unconditional optimal fourth-order error estimates, in particular the discrete maximum-norm error analysis for both the primal and relaxation variables are derived. However, until then, only \textit{unconditional} and \textit{optimal-order} error analysis was established for the \textit{one-dimensional} NLS-type equations. More recently, Gao et al. \cite{GFW2026} extended the relaxation compact difference framework \cite{ZHOU2025} to the multi-dimensional coupled nonlinear Schr\"{o}dinger (CNLS) system, and by leveraging an auxiliary error system together with a specially designed cut-off technique, optimal-order error estimates are rigorously proved for the primal variables in the discrete $H^1$-norm and for the auxiliary relaxation variables in the discrete $L^2$-norm. This paper substantially advances the \textit{unconditional} and \textit{optimal-order} error analysis of fully discrete relaxation finite difference methods from \textit{one-dimensional} to \textit{multi-dimensional} model. The relaxation technique has also been widely integrated with finite element discretizations for Schr\"{o}dinger-type equations (see, e.g., \cite{AKKM2023,LYY2026}). 
It is worth noting, however, that in most existing works, the error analysis is carried out under a coupling condition between the temporal and spatial mesh sizes, such as $\tau\leq Ch$ (where $\tau$ and $h$ are the temporal and spatial mesh sizes, respectively), owing to the use of inverse inequality or Sobolev embedding inequality. Despite the growing interest in this direction, studies that systematically investigate the relaxation approach within the finite difference or finite element context are still quite limited, and many fundamental issues, such as optimal-order error estimates without restrictive mesh-ratio constraints, or extensions to numerical schemes on nonuniform temporal grids, remain largely unexplored. This underscores the need for further theoretical and numerical developments in this area.

As previously discussed, the classical Besse's relaxation approach and the corresponding numerical analyses are essentially developed on \textit{uniform} temporal grids. However, for long-term stable and efficient simulations, it is necessary to develop linear relaxation-type structure-preserving numerical schemes on \textit{nonuniform} temporal grids. This would enable the design of a reliable adaptive time-stepping strategy to efficiently improve computational efficiency. Although the underlying Besse's relaxation framework can be adapted to nonuniform temporal grids \cite{AKKM2023}, a rigorous error analysis remains absent and is far from straightforward. The main difficulty lies in the staggered algebraic relation 
\begin{equation}\label{model:RelaxationUpdate} 
  \Psi^{n+1/2}=\big(1+\frac{\tau_{n+1}}{\tau_n}\big)|U^n|^2-\frac{\tau_{n+1}}{\tau_n}\Psi^{n-1/2},
\end{equation}
for which the neighboring half-time levels are symmetric with respect to the time level $t_n$ only on \textit{uniform} temporal grids. In fact, on uniform grids, this leads to a constant-coefficient error recursion governed by a fixed operator (see $\mal C_h$ in Eq.~(4.8) and Lemmas~2.6--2.7 of \cite{GFW2026}, or $B_h$ in part~9 and Lemma~2.4 of \cite{ZG2023}). On nonuniform grids, however, this symmetry is destroyed, and the corresponding propagator becomes a variable-step-dependent operator (see $\mal B_h^{n+1,n}$ introduced in Lemma~\ref{lem:single-step-operator}). Consequently, the analysis involves products of variable-step operators (see $\mal B_{m,\ell}$ in Lemma~\ref{lem:multi-step-operator}) rather than 
powers of a fixed operator (see $\mal C_h^m$ in Eq.~(4.9) of \cite{GFW2026}). Therefore, the error analysis tools employed in the uniform-step relaxation method cannot be directly extended to nonuniform meshes.

To address the aforementioned difficulties, in this paper we propose a novel auxiliary-variable-update mechanism specifically tailored to the variable-step numerical scheme and its error analysis. Rather than propagating the particle density variable $\psi=|u|^2$ at staggered half-time levels through the classical algebraic relation \eqref{model:RelaxationUpdate}, we introduce an equivalent evolution equation \eqref{model:psi-t} derived directly from the SP system itself. Its numerical approximation is then updated via a discrete dynamic equation \eqref{scheme:main-psi} at integer-time levels, while the Poisson potential function is discretized at half-time levels via \eqref{scheme:main-phi}, where the right-hand side is handled explicitly via the variable-step extrapolation \eqref{scheme:extrapolate-psi}. In this manner, the relaxation-variable equation \eqref{scheme:main-psi} explicitly incorporates the variable time steps $\tau_n$, yielding an error equation that is considerably more amenable to the variable-step numerical analysis. In fact, we prove that both the single-step and multi-step variable-step propagators are controlled by the estimates established in Lemmas~\ref{lem:single-step-operator} and \ref{lem:multi-step-operator}, respectively. As a consequence, optimal-order error estimates are derived without imposing any coupling condition between the temporal and spatial mesh sizes. More precisely, the proposed variable-step linear relaxation-type compact difference (LRCD) scheme achieves the optimal-order error bound $\mal{O}(\tau^2+h^4)$ in the discrete $H^1$- and $L^\infty$-norms. In summary, the proposed scheme retains the linear and sequential implementation of the original Besses's relaxation approach, while simultaneously providing an unconditional and optimal convergence estimate on \textit{nonuniform} temporal grids.
The main contributions of this paper are summarized as follows.
\begin{itemize}
    \item A variable-step, fully decoupled LRCD scheme is constructed for the two-dimensional SP system. Owing to the introduction of an auxiliary density variable and the use of staggered temporal grids, the wave function, the Poisson potential, and the auxiliary density variable can be computed sequentially,  in a linear and fully decoupled manner, thereby significantly improving the computational efficiency.

    \item The unique solvability and discrete physical properties of the proposed scheme are established. In particular, the discrete mass is shown to be preserved exactly, and the auxiliary particle density variable is proven to satisfy the pointwise density compatibility relation $ \Psi^n=|U^n|^2$, which is consistent with the continuous-level definition in \eqref{model:psi}. This property plays an important role in both the physical structure-preserving analysis and the subsequent error estimates.

    \item A rigorous variable-step error analysis is established for the proposed LRCD scheme. By introducing a suitable auxiliary error system \eqref{aerr:phi}--\eqref{aerr:psi} with appropriately designed cut-off coefficients and deriving key estimates for variable-step operators in Lemmas~\ref{lem:single-step-operator}--\ref{lem:multi-step-operator}, optimal-order error bounds of $\mal{O}(\tau^2+h^4)$ in the discrete $H^1$- and $L^\infty$-norms are derived without any mesh-ratio condition. To the best of the authors' knowledge, this is the first \textit{unconditional} and \textit{optimal-order} error analysis under the maximum norm for a \textit{variable-step} relaxation-type numerical scheme, and is thus of significant theoretical importance.

    \item Notably, building on the variable-step LRCD scheme, a reliable solution-variation-based adaptive time-stepping strategy is developed in Algorithm \ref{alg:adaptive}, thereby rendering long-term  simulations both feasible and computationally efficient. Extensive numerical experiments in Section~\ref{sec:numer_exper} corroborate this claim: at comparable error levels, both the CPU times and the total numbers of time steps consumed in the simulations are substantially reduced.
\end{itemize}

The remainder of this paper is organized as follows. In Section \ref{sec:preliminary}, some notations and key lemmas are introduced. In Section \ref{sec:scheme}, the novel variable-step relaxation-type compact difference scheme for the SP system is proposed, and its unique solvability as well as discrete conservation properties are established. In Section \ref{sec:err_estimate}, unconditional and optimal-order error estimates are derived in the discrete $H^1$- and $L^\infty$-norms. In Section \ref{sec:numer_exper}, numerical experiments are presented to verify the theoretical convergence rates and discrete mass conservation property. Moreover, a solution-variation-based adaptive time-stepping strategy is designed, and the computational efficiency of the proposed adaptive time-stepping method is verified. Finally, concluding remarks are given in Section \ref{sec:conclu}. Throughout this paper, we denote by $C$, with or without subscripts, a generic positive constant that is independent of the mesh parameters $h$ and $\tau$, but may take different values in different occurrences.

\section{Preliminaries}\label{sec:preliminary}
In this section, we first introduce some notations for the temporal and spatial discretizations.
For a given positive integer $M$, we define a set of uniform spatial grids consisting of spatial points $(x_j,y_k)=(jh,kh)$ for $j,k=0, 1,\ldots,M$, with grid size $h={L}/{M}$. In addition, we consider a nonuniform temporal partition $ 0 = t_{0} < t_{1} < \ldots < t_{N} = T$ with time steps $ \tau_{n} = t_{n} - t_{n-1} $ for $ 1 \leq n \leq N $. Let $ \tau = \max_{1 \leq n \leq N} \tau_{n}$ and $\tau_{\min}=\min_{1 \leq n \leq N} \tau_{n}$ denote the maximum and minimum time steps, respectively. We assume that the temporal partition is regular in the sense that $\tau/\tau_{\min} \leq \kappa$ for some positive constant $\kappa$ ($\ge 1$). For $n \geq 2$, define the adjacent time-step ratio $ \kappa_{n} = \tau_{n}/\tau_{n-1}$, and it is clear that $1/\kappa \le \kappa_{n} \le \kappa$. Moreover, we introduce a set of staggered half-time levels $t_{n-1/2} = {(t_{n-1}+t_n)}/{2}$, the midpoint of each interval $[t_{n-1}, t_n]$  for $1\leq n \leq N$. The real-valued Poisson potential variable shall be approximated at these staggered nodes. 
	
Let	$\omega=\{(j,k)\mid 1\leq j, k\leq M-1\}$, $\gamma=\{(j,k)\mid j=0\text{ or }j=M,\ \text{or }k=0\text{ or }k=M\}$, and set $\bar{\omega}=\omega\cup\gamma$. We define the following discrete spaces of grid functions:
	\begin{equation*}
        \begin{gathered}
            \mal{V}_h = \{ v = (v_{j,k}) \mid v_{j,k} \in \mbb{C},\ (j,k) \in \bar{\omega} \}, \qquad
            \mal{V}_h^\circ = \{ v \in \mal{V}_h \mid v_{j,k} = 0 \text{ for } (j,k) \in \gamma \}, \\
            \mal{W}_h = \{ w = (w_{j,k}) \mid w_{j,k} \in \mbb{R},\ (j,k) \in \bar{\omega} \}, \qquad
            \mal{W}_h^\circ = \{ w \in \mal{W}_h \mid w_{j,k} = 0 \text{ for } (j,k) \in \gamma \}.
        \end{gathered}
    \end{equation*}
For any $v,q\in\mal{V}_h$ (or $\mal{W}_h$), we introduce the standard first-order and second-order spatial difference operators:
	\begin{equation*}
        \begin{aligned}
            & \delta_x v_{j,k} = \frac{v_{j+1,k} - v_{j,k}}{h}, \quad
            & & \delta_x^2 v_{j,k} = \frac{v_{j+1,k} - 2v_{j,k} + v_{j-1,k}}{h^2}, \\
            & \delta_y v_{j,k} = \frac{v_{j,k+1} - v_{j,k}}{h}, \quad
            & & \delta_y^2 v_{j,k} = \frac{v_{j,k+1} - 2v_{j,k} + v_{j,k-1}}{h^2}.
        \end{aligned}
    \end{equation*}
Moreover, the compact (averaging) operators $\mal{A}_{x}$ and $\mal{A}_{y}$ along each spatial direction are given by
	\begin{equation*}
		\begin{aligned}
			(\mal{A}_xv)_{j,k}&=
			\begin{cases}
				\frac{1}{12}(v_{j-1,k}+10v_{j,k}+v_{j+1,k}), & 1\leq j\leq M-1, \\
				v_{j,k},                                     & j=0\text{ or }j=M,
			\end{cases} \\
			(\mal{A}_yv)_{j,k}&=
			\begin{cases}
				\frac{1}{12}(v_{j,k-1}+10v_{j,k}+v_{j,k+1}), & 1\leq k\leq M-1, \\
				v_{j,k}, & k=0\text{ or }k=M.
			\end{cases}
		\end{aligned}
	\end{equation*}
For convenience, we additionally denote $ \mal{A}_h = \mal{A}_x \mal{A}_y$ and $\Lambda_h = \mal{A}_y \delta_x^2 + \mal{A}_x \delta_y^2$. Furthermore, the discrete inner products and associated norms are defined as follows:
	\begin{equation*}
		\begin{gathered}
			(v,q)=h^2\sum_{j=1}^{M-1}\sum_{k=1}^{M-1}v_{j,k}\overline{{q}_{j,k}}, \quad \|v\|=\sqrt{(v,v)},\\
			\langle\delta_xv,\delta_xq\rangle=h^2\sum_{j=0}^{M-1}\sum_{k=0}^{M-1}
			(\delta_xv_{j,k})(\overline{\delta_x{q}_{j,k}}),\quad
			\langle\delta_yv,\delta_yq\rangle=h^2\sum_{j=0}^{M-1}\sum_{k=0}^{M-1}
			(\delta_yv_{j,k})(\overline{\delta_y{q}_{j,k}}), \\
			 \quad
			|v|_{1,x}=\sqrt{\langle\delta_xv,\delta_xv\rangle}, \quad
			|v|_{1,y}=\sqrt{\langle\delta_yv,\delta_yv\rangle}, \quad
			|v|_1=\sqrt{|v|_{1,x}^2+|v|_{1,y}^2}, \\
			\|v\|_1=\sqrt{\|v\|^2+|v|_1^2}, \quad 		\|v\|_\infty=\max_{0\leq j,k\leq M }|v_{j,k}|.
		\end{gathered}
	\end{equation*}
Finally, for any grid function $\{w^{n}\}_{n=0}^{N}$, we define the discrete temporal operators
    $$
        \delta_t w^{n+1} = \frac{w^{n+1} - w^{n}}{\tau_{n+1}}, \quad
        \widetilde{w}^{n+1/2} = \frac{w^{n+1} + w^{n}}{2}.
    $$
    
Next, we introduce some preliminary lemmas that will be frequently used in the numerical analysis.
    \begin{lemma}[\cite{LHL2021}]\label{lem:discrete-embedding}
        For any $w\in\mal{V}_h^\circ$, there exists a positive constant $C_{\Omega}$ such that
			\begin{equation*}
				\|w\|_\infty\leq C_{\Omega}\big(\|w\|+\|\Lambda_h w\|\big).
			\end{equation*}
    \end{lemma}
	\begin{lemma}[\cite{pachpatte1988}]\label{lem:poincare}
        For any $w\in\mal{V}_h^\circ$, there exists a positive constant $C_{\Omega}$ such that
			\begin{equation*}
				\|w\|\leq C_{\Omega} |w|_1.
			\end{equation*}
    \end{lemma}
	\begin{lemma}[\cite{XSS2012}]\label{lem:compact-bound}
        For any $w\in\mal{V}_h^\circ$, we have
			\begin{equation*}
				\tfrac{4}{9}\|w\|\leq\|\mal{A}_{h}w\|\leq\|w\|, \quad
				\|\mal{A}_{h}^{-1}w\|\leq \tfrac{9}{4}\|w\|.
			\end{equation*}
    \end{lemma}
	\begin{lemma}[\cite{GFW2026}]\label{lem:compact-selfadjoint-real}
        For any $w,v\in\mal{V}_h^\circ$, we have
			\begin{equation*}
				(\mal{A}_{h}w,v)=(w,\mal{A}_{h}v), \quad
				(\Lambda_{h}w,v)=(w,\Lambda_{h}v), \quad
				(\mal{A}_{h}^{-1}\Lambda_{h}w,v)=(w,\mal{A}_{h}^{-1}\Lambda_{h}v).
			\end{equation*}
			Furthermore, it follows that
			\begin{equation*}
				(\mal{A}_{h}w,w), \quad
				(\Lambda_{h}w,w), \quad
				(\mal{A}_{h}^{-1}\Lambda_{h}w,w)
				\in \mathbb{R}.
			\end{equation*}
	\end{lemma}		
    \begin{lemma}[\cite{GFW2026}]\label{lem:lambda-bound}
        For any $w\in\mal{V}_h^\circ$, we have
			\begin{equation*}
				\tfrac{2}{3} |w|_1^2\leq-(\Lambda_h w,w)\leq |w|_1^2.
			\end{equation*}
	\end{lemma}
    \begin{lemma}\label{lem:H2}
        For any $w\in\mal{V}_h^\circ$, we have
            \begin{equation*}
                \| \Lambda_h w \|^2 \leq \big( \mal{A}_h^{-1} \Lambda_h w, \Lambda_h w \big).
            \end{equation*}
    \end{lemma}
    \begin{proof} 
        It is well known that the compact operator $\mal{A}_h$ is self-adjoint and positive definite, with eigenvalues satisfying (see, e.g., \cite{ZY2013})
        $$
            \sigma(\mal{A}_h) \subset \big[ \tfrac{4}{9}, 1 \big].
        $$
        Therefore, the operator $\mal A_h-\mal A_h^2$ is positive semidefinite, which implies that $(\mal{A}_h z, z) \geq (\mal{A}_h^2 z, z)$. Hence, for any $w\in\mal{V}_h^\circ$, by setting $z=\mal A_h^{-1}\Lambda_h w$, we obtain $ \mal{A}_h z = \Lambda_h w$ and
        $$
            \| \Lambda_h w \|^2 = \| \mal{A}_h z \|^2 = ( \mal{A}_h z, \mal{A}_h z ) = ( \mal{A}_h^2 z, z ) \leq ( \mal{A}_h z, z ) = ( z, \mal{A}_h z ) = ( \mal{A}_h^{-1} \Lambda_h w, \Lambda_h w ),
        $$
    where Lemma \ref{lem:compact-selfadjoint-real} is applied. Thus, the conclusion is proved.
    \end{proof}

    \begin{lemma}[\cite{Sun2018}]\label{lem:summation_by_parts}
    Let $\{ v^{n+1/2} \}_{n=0}^{N-1} \subset \mal{V}_h^\circ$ and $\{ w^{n} \}_{n=0}^{N} \subset \mal{V}_h^\circ.$ For any $0 \leq \ell \leq m \leq N-1,$ there holds
            $$
            \begin{aligned}
                \sum_{n=\ell}^m \big( v^{n+1/2}, w^{n+1} - w^{n} \big)
                & = \big( v^{m+1/2}, w^{m+1} \big)
                - \big( v^{\ell+1/2}, w^\ell \big)  - \sum_{n=\ell+1}^m \big( v^{n+1/2} - v^{n-1/2}, w^{n} \big).
            \end{aligned}
            $$
    \end{lemma}
    
Let $\mal{T}_{h}^{n}, \mal{S}_{h}^{n}:\mal{V}_h^{\circ}\mapsto\mal{V}_h^{\circ}$ be two step-dependent linear operators defined, for $1\leq n\leq N$, by
    \begin{equation*}
        \mal{T}_h^{n} = \mal{I}_h - \frac{\mrm{i}\lambda \tau_n}{2} \mal{A}_h^{-1} \Lambda_h, \quad \mal{S}_h^{n} = \mal{I}_h + \frac{\mrm{i}\lambda \tau_n}{2} \mal{A}_h^{-1} \Lambda_h,
    \end{equation*}
 where $\mal{I}_h:\mal{V}_h^\circ\mapsto\mal{V}_h^\circ$ denotes the identity operator. Moreover, to accommodate the use of variable time steps, we introduce the following time-staggered operator 
	\begin{equation*}
		\mal{B}_h^{n+1,n}=(\mal{T}_h^{n+1})^{-1}\mal{S}_h^{n}, \quad 1\leq n\leq N-1.
	\end{equation*}
The following two operator estimates play a crucial role in the error analysis for variable time steps.
    \begin{lemma}[Single-step operator estimate]\label{lem:single-step-operator} For each $1\leq n\leq N$,
		the operator $\mal{T}_h^{n}$ is invertible and satisfies 
		$$
		      \|(\mal{T}_h^{n})^{-1}v\|\leq\|v\|, \quad \forall v\in\mal{V}_h^\circ.
		$$
		Moreover, for any $v\in\mal{V}_h^\circ$, there holds
		$$
			\|\mal{B}_h^{n+1,n}v\| \le \kappa\|v\|, \quad 1\leq n\leq N-1.
		$$
    \end{lemma}
    \begin{proof} 
        The invertibility of $(\mal{T}_h^{n})^{-1}$ and  the corresponding estimate for its inverse follow by the same argument as in Lemma 2.10 of \cite{ZHOU2025} (see also Lemma 2.4 of \cite{ZG2023}). However, the estimate for $\|\mal{B}_h^{n+1,n}v\|$ differs slightly from that in \cite{ZHOU2025,ZG2023} due to the variable time steps. We present the new proof below. 

        Set $w = \mal{B}_h^{n+1,n} v = ( \mal{T}_h^{n+1} )^{-1} \mal{S}_h^n v$, which implies that $ \mal{T}_h^{n+1} w = \mal{S}_h^n v.$ By the definitions of $\mal{T}_h^{n+1}$ and $\mal{S}_h^n$, we have
        $$
    	   w-v = \frac{\mrm{i}\lambda}{2}\mal A_h^{-1}\Lambda_h (\tau_{n+1}w+\tau_nv).
        $$
        Then, taking the discrete inner product with $\tau_{n+1}w + \tau_n v$ and keeping the real part yields
        $$
            \Re ( w - v, \tau_{n+1} w + \tau_n v) = 0.
        $$
        where Lemma \ref{lem:compact-selfadjoint-real} is used. Consequently, we obtain
    \begin{equation}\label{eq:two-cases}
       	\tau_{n+1}\|w\|^2-\tau_n\|v\|^2 
         = (\tau_{n+1}-\tau_n) \Re (w,v).
     \end{equation}
        	
        Suppose  first that $\tau_n\leq\tau_{n+1}$. Then, using $\Re(w,v) \leq \|w\| \|v\|$, it follows from \eqref{eq:two-cases} that
        $$
            \tau_{n+1}\|w\|^2-\tau_n\|v\|^2 \leq (\tau_{n+1}-\tau_n) \|w\| \|v\|.
        $$
        After a simple simplification, we get
        $$
            (\tau_{n+1}\|w\|+\tau_n\|v\|)(\|w\|-\|v\|)  \leq0,
        $$
        and hence $\|w\|\leq\|v\|$. 
            
        Now consider the remaining case $\tau_n>\tau_{n+1}$, i.e., $\tau_{n+1}-\tau_n < 0$. In light of $\Re (w, v) \geq -\| w \| \| v \|$, we have $( \tau_{n+1}-\tau_n ) \Re (w, v) \leq (\tau_{n}-\tau_{n+1})\| w \| \| v \|$.
        Combining this with \eqref{eq:two-cases} yields
        $$
            \tau_{n+1}\|w\|^2-\tau_n\|v\|^2 \leq (\tau_{n}-\tau_{n+1})\| w \| \| v \|.
        $$
        This implies
        $$
        	(\tau_{n+1}\|w\|-\tau_n\|v\|) (\|w\|+\|v\|) \leq 0,
        $$
        and consequently
        $$
        	\|w\| \leq \frac{\tau_n}{\tau_{n+1}}\|v\| =\frac{1}{\kappa_{n+1}}\|v\|.
        $$
               
        Therefore, we arrive at the following conclusion:
    	$$
            \| \mal{B}_h^{n+1,n} v \| = \| w\| \leq \max \left\{ 1, \frac{1}{\kappa_{n+1}} \right\} \| v \| \leq \kappa \| v \|.
        $$
        Thus the lemma is proved.
    \end{proof}
    
    \begin{lemma}[Multi-step operator estimate]\label{lem:multi-step-operator}   
        For $1 \leq \ell \leq m \leq N-1$, define the multi-step operator
        $$
            \mal{B}_{m,\ell}= \mal{B}_h^{m+1,m}\mal{B}_h^{m,m-1}\ldots \mal{B}_h^{\ell+1,\ell}.
        $$
        Furthermore, set $\mal{B}_{m,m+1}=\mal{I}_h$. Then, for any $v\in\mal{V}_h^\circ$, we have
    	$$
    		\|\mal{B}_{m,\ell}v\| \leq \kappa\|v\|, \quad 1 \leq \ell \leq m+1.
    	$$
    \end{lemma}
    \begin{proof} 
        Note that all operators $\{\mal{T}_h^n\}$ and $\{\mal{S}_h^n\}$ are polynomials in $\mal{A}_h^{-1}\Lambda_h$. Consequently, $\mal{T}_h^n$, $\mal{S}_h^n$, and $(\mal{T}_h^n)^{-1}$ commute with each other. Hence,
        $$
        	\mal{B}_{m,\ell} = ( \mal{T}_h^{m+1} )^{-1} \mal{S}_h^m ( \mal{T}_h^m )^{-1} \mal{S}_h^{m-1} \ldots ( \mal{T}_h^{\ell+1} )^{-1} \mal{S}_h^\ell = \left[ \prod_{n=\ell+1}^{m} (\mal{T}_h^n)^{-1}\mal{S}_h^n \right] (\mal{T}_h^{m+1})^{-1}\mal{S}_h^\ell.
        $$
        By Lemma 2.10 of \cite{ZHOU2025}, for any $v\in\mal{V}_h^\circ$, we have  
        $$
        	\|(\mal{T}_h^n)^{-1} \mal{S}_h^n v\| =\|v\|	 \Longrightarrow\|\mal{B}_{m,\ell}v\| \le \|(\mal{T}_h^{m+1})^{-1}\mal{S}_h^\ell v\|.
        $$
        Then, following the same argument as in the proof of Lemma \ref{lem:single-step-operator}, we obtain
        $$
            \| \mal{B}_{m,\ell} v \| \leq \max \left\{ 1, \frac{\tau_\ell}{\tau_{m+1}} \right\} \| v \| \leq \kappa \| v \|,
        $$
        which proves the desired conclusion.
    \end{proof}

\section{A novel variable-step LRCD scheme}\label{sec:scheme}
To circumvent the numerical analysis difficulties that arise in the variable-step setting when using the original Besse's relaxation technique  \cite{BC2004}, we do not update the auxiliary density variable 
    \begin{equation}\label{model:psi}
        \psi(x,t)=|u(x,t)|^2 
    \end{equation}
via the classical algebraic equation. Instead, we adopt a dynamic update based on an equivalent evolution equation, which shall prove to be more convenient for the analysis of the variable-step relaxation scheme. Indeed, differentiating \eqref{model:psi} with respect to $t$ yields
    \begin{equation}\label{psi-t}
        \psi_t=(u\overline{u})_t=u_t\overline{u}+u\overline{u_t}=2\Re\, (u_t\,\overline{u}).
    \end{equation}
Moreover, the nonlinear Schr\"{o}dinger equation \eqref{model:sp:e1} implies
    \begin{equation}\label{model:s}
        u_t=\mrm{i}(\lambda\Delta u-\phi u).
    \end{equation}
Substituting \eqref{model:s} into \eqref{psi-t} and using the fact that $\phi$ is a real-valued function, we obtain
    \begin{equation}\label{model:psi-t}
           \psi_t=-2\Im\big[(\lambda\Delta u-\phi u)\overline{u}\big]=-2\lambda\Im \big[(\Delta u)\overline{u}\big],
    \end{equation}
which serves as the basis for our time-stepping strategy.
        
Now, substituting \eqref{model:psi} and \eqref{model:psi-t} into the original SP system \eqref{model:sp} yields the following equivalent reformulation:
    \begin{equation}\label{model:reformed-system}
		\begin{cases}
			\mrm{i}u_t+\lambda\Delta u-\phi u=0, & \qquad \text{in } \Omega \times (0, T], \\
			\Delta \phi=\psi, &\qquad \text{in } \Omega \times (0, T], \\
			\psi_t=-2\lambda\Im\big[(\Delta u)\overline{u}\big], & \qquad \text{in } \Omega \times (0, T], \\
            u(x, 0) = u_o(x), \quad\psi(x,0)=|u_o(x)|^2, 	& \qquad \text{in } \Omega \times \{0\},               \\
			u(x,t) = 0, \quad \phi(x,t) = 0,                            
			& \qquad \text{on }  \partial\Omega \times [0,T].
		\end{cases}
	\end{equation}
We take this reformulated system \eqref{model:reformed-system} as the starting point for proposing a novel variable-step relaxation compact difference scheme that is both linear and fully decoupled.

\subsection{A novel variable-step, linear, and fully decoupled scheme}\label{subsec:fully-decoupled-scheme}
To construct a fully decoupled, linear, and high-order variable-step numerical scheme, we utilize the Crank--Nicolson method together with a time-staggered framework for temporal discretization, combined with a fourth-order compact finite difference method defined in Section \ref{sec:preliminary} for spatial discretization. In particular, a refined prediction-correction approach for the initialization is adopted to obtain a fully second-order accurate approximation for all variables.

Let $U^{n}$ and $\Psi^{n}$ be the numerical approximations of $u(\cdot,t_n)$ and $\psi(\cdot,t_n)$, respectively, evaluated at integer-time levels $t_{n}$. Meanwhile, let $\Phi^{n+1/2}$ denote the approximation of $\phi(\cdot,t_{n+1/2})$ defined at staggered half-time levels $t_{n+1/2}$. For $1\leq n\leq N-1$, we define the linear extrapolation 
 \begin{equation}\label{scheme:extrapolate-psi}
    \widehat{\Psi}^{n+1/2} = ( 1 + \frac{\kappa_{n+1}}{2}) \Psi^{n} - \frac{\kappa_{n+1}}{2} \Psi^{n-1}, 
 \end{equation} 
 and for $n=0$, $\widehat\Psi^{1/2} = |U^{1/2}|^2$, where $U^{1/2}$ is to be determined by a prediction approach. Then, a novel variable-step LRCD scheme is proposed as follows:
	
\paragraph{\indent \bf Step 1}	
Set $U^0=u_o\in\mal{V}_h^\circ$ and $\Psi^0=|U^0|^2 \in\mal{W}_h^\circ$. Find $(\Phi^0,U^{1/2})\in\mal{W}_h^\circ \times \mal{V}_h^\circ$ such that 
    \begin{subequations}\label{scheme:init}
        \begin{empheq}[left=\empheqlbrace]{align}
            & \Lambda_h \Phi^0 = \mal{A}_h \Psi^0, \label{scheme:init-phi} \\
            & \mrm{i} \mal{A}_h \frac{U^{1/2} - U^0}{\tau_1 / 2} + \lambda \Lambda_h \frac{U^{1/2} + U^0}{2} - \mal{A}_h \Big( \Phi^0 \frac{U^{1/2} + U^0}{2} \Big) = 0. \label{scheme:init-u-half} 
        \end{empheq}
And then, find $(\Phi^{1/2}, U^1)\in \mal{W}_h^\circ \times \mal{V}_h^\circ$ such that
        \begin{empheq}[left=\empheqlbrace]{align}
            & \Lambda_h \Phi^{1/2} = \mal{A}_h \Psi^{1/2}, \label{scheme:init-phi-half} \\
            & \mrm{i} \mal{A}_h \delta_t U^1 + \lambda\Lambda_h \widetilde{U}^{1/2} - \mal{A}_h \big( \Phi^{1/2} \widetilde{U}^{1/2} \big) = 0. \label{scheme:init-u-one}
        \end{empheq}
Finally, update $ \Psi^1 \in\mal{W}_h^\circ $ explicitly via
    \begin{equation}\label{scheme:init-psi-one}
        \delta_t \Psi^1 = - 2\lambda \Im \left[ \big( \mal{A}_h^{-1} \Lambda_h \widetilde{U}^{1/2} \big) \overline{\widetilde{U}^{1/2}} \right]. 
    \end{equation}
\end{subequations}
    
\paragraph{\indent \bf Step 2}
For $1\leq n\leq N-1$, first compute $(\Phi^{n+1/2}, U^{n+1}) \in \mal{W}_h^\circ \times \mal{V}_h^\circ $ by
    \begin{subequations}\label{scheme:main}
        \begin{empheq}[left=\empheqlbrace]{align}
            & \Lambda_h \Phi^{n+1/2} = \mal{A}_h \widehat\Psi^{n+1/2},\label{scheme:main-phi} \\
             & \mrm{i} \mal{A}_h \delta_t U^{n+1} + \lambda \Lambda_h \widetilde{U}^{n+1/2} - \mal{A}_h \big( \Phi^{n+1/2} \widetilde{U}^{n+1/2} \big) = 0, \label{scheme:main-u} 
        \end{empheq}
    and then update $\Psi^{n+1}  \in \mal{W}_h^\circ $ explicitly by
        \begin{equation}\label{scheme:main-psi}
        \delta_t \Psi^{n+1} = - 2 \lambda\Im \left[ \big( \mal{A}_h^{-1} \Lambda_h \widetilde{U}^{n+1/2} \big)\, \overline{\widetilde{U}^{n+1/2}} \right]. 
        \end{equation}
    \end{subequations}
	
\begin{remark}\label{rem:solu}
We note that the proposed variable-step LRCD scheme \eqref{scheme:init}--\eqref{scheme:main} is linear, fully decoupled, and can be solved sequentially. In practical implementations, \eqref{scheme:init-u-one} and \eqref{scheme:main-u} can be written as the following sparse linear algebra systems:
	$$
        \frac{\mrm{i}}{\tau_{n+1}} \mal{A}_h U^{n+1} + \frac{\lambda}{2} \Lambda_h U^{n+1} - \frac{1}{2} \mal{A}_h \big( \Phi^{n+1/2} U^{n+1} \big) = \frac{\mrm{i}}{\tau_{n+1}} \mal{A}_h U^n - \frac{\lambda}{2} \Lambda_h U^n + \frac{1}{2} \mal{A}_h \big( \Phi^{n+1/2} U^n \big),
    $$
for $0 \leq n \leq N-1$. Moreover, \eqref{scheme:init-psi-one} and \eqref{scheme:main-psi} can be equivalently expressed as
    $$
        \Psi^{n+1} = \Psi^{n} - 2 \lambda \tau_{n+1} \Im \left[ \big( \mal{A}_h^{-1} \Lambda_h \widetilde{U}^{n+1/2} \big) \,\overline{\widetilde{U}^{n+1/2}} \right],  
    $$
which provides an explicit update for $\Psi^{n+1}$ for $0 \leq n \leq N-1$.
\end{remark}
    
\subsection{Unique solvability and discrete conservation laws}
We next prove the unique solvability and the discrete conservation properties of the proposed variable-step LRCD scheme.
\begin{theorem}[Unique solvability]\label{thm:unique-solvability} 
There exist unique solutions $\{U^{n+1}, \Phi^{n+1/2}, \Psi^{n+1}\}_{n=0}^{N-1}\subset\mal{V}_h^\circ \times \mal{W}_h^\circ \times \mal{W}_h^\circ$ for the proposed variable-step LRCD scheme \eqref{scheme:init}--\eqref{scheme:main}.
\end{theorem}
\begin{proof} 
As discussed in Remark \ref{rem:solu}, $\Psi^{n+1}$ is updated explicitly and is directly related to the unique solvability of $U^{n+1}$. Note that the matrix corresponding to the discrete Laplace operator $\Lambda_h$ is invertible. Therefore, once the right-hand side is known, each of the discrete Poisson equations \eqref{scheme:init-phi}, \eqref{scheme:init-phi-half}, and \eqref{scheme:main-phi} admits a unique solution $\Phi^{n+1/2} \in \mal{W}_h^\circ$. We also observe that the uniqueness of their right-hand sides reduces to proving the unique solvability of \eqref{scheme:init-u-half}, \eqref{scheme:init-u-one}, and \eqref{scheme:main-u}, which can be established by arguments similar to those in Theorem 2.8 of Ref. \cite{GFW2026}. For completeness, we still present the detailed proof below.

For $\sigma>0$ and a given real-valued grid function $\chi\in\mal W_h^\circ$, we define a linear operator $\mal{L}_\sigma[\chi]:\mal V_h^\circ\to\mathcal V_h^\circ$ by
    $$
    	\mal{L}_\sigma[\chi]\eta := \mrm{i}\eta +\frac{\lambda \sigma}{2}\mal{A}_h^{-1}\Lambda_h\eta -\frac{\sigma}{2}\chi\eta.
    $$
For any $\eta\in\mal V_h^\circ$, Lemma \ref{lem:compact-selfadjoint-real} yields 
    $$
        \Im \bigl( \mal{L}_\sigma[\chi] \eta, \eta \bigr) = \| \eta \|^2 \Longrightarrow Ker\bigl(\mal{L}_\sigma[\chi]\bigr)=\{0\}.
    $$
Since $\mal V_h^\circ$ is finite dimensional, $\mal{L}_\sigma[\chi]$ is invertible. Indeed, after applying $\mal A_h^{-1}$ to both sides of \eqref{scheme:init-u-half}, \eqref{scheme:init-u-one}, and \eqref{scheme:main-u}, respectively, we obtain  
    $$
		\mal{L}_\sigma[\chi]\eta = \mrm{i}g -\frac{\lambda \sigma}{2}\mal A_h^{-1}\Lambda_h g +\frac{\sigma}{2}\chi g,
    $$
with the correspondences 
    $$ 
    (\sigma, \chi, \eta, g) = 
        \begin{cases} 
            \left( \dfrac{\tau_1}{2}, \Phi^0, U^{1/2}, U^0 \right), & \text{for \eqref{scheme:init-u-half}}, \\[6pt] 
            \bigl( \tau_1, \Phi^{1/2}, U^1, U^0 \bigr), & \text{for \eqref{scheme:init-u-one}}, \\[4pt] 
            \bigl( \tau_{n+1}, \Phi^{n+1/2}, U^{n+1}, U^n \bigr), & \text{for \eqref{scheme:main-u}}. 
        \end{cases}
    $$
Hence, the discrete Schr\"{o}dinger equation \eqref{scheme:init-u-half}, \eqref{scheme:init-u-one} and \eqref{scheme:main-u} are all uniquely solvable. Thus, the theorem is completely proved.
\end{proof}

The following theorem establishes a discrete analogue of the mass conservation law \eqref{model:conserveMass}.
\begin{theorem}[Discrete mass conservation]\label{thm:mass-conservation}
The variable-step LRCD scheme \eqref{scheme:init}--\eqref{scheme:main} conserves the discrete mass in the sense that
    $$
        \|U^{n}\|^2=\|U^{0}\|^2, \quad 1\leq n\leq N.
	$$
\end{theorem}
\begin{proof} 
Applying the operator $\mal{A}_h^{-1}$ to both sides of \eqref{scheme:init-u-one} and \eqref{scheme:main-u} gives
	\begin{equation}\label{eq:mass-proof}
		\mrm{i} \delta_tU^{n+1}+\lambda \mal{A}_h^{-1}\Lambda_h \widetilde{U}^{n+1/2}-\Phi^{n+1/2} \widetilde{U}^{n+1/2}=0, \quad 0\leq n\leq N-1.
	\end{equation}
Taking the discrete inner product of \eqref{eq:mass-proof} with $\widetilde{U}^{n+1/2}$ and then taking the imaginary part yields
	$$
	   \Re (\delta_tU^{n+1},\widetilde{U}^{n+1/2})+\lambda\Im (\mal{A}_h^{-1}\Lambda_h\widetilde{U}^{n+1/2}, \widetilde{U}^{n+1/2})-\Im(\Phi^{n+1/2}\widetilde{U}^{n+1/2}, \widetilde{U}^{n+1/2})=0.
	$$
Since $\Phi^{n+1/2}$ is real-valued, Lemma \ref{lem:compact-selfadjoint-real} implies that the last two terms vanish. Moreover, using the identity 
    $$
        \Re(\delta_tU^{n+1},\widetilde{U}^{n+1/2})=\frac{1}{2 \tau_{n+1}}(\|U^{n+1}\|^{2}-\|U^{n}\|^{2}),
    $$
we obtain the desired discrete mass conservation law.
\end{proof}

The following theorem shows that the auxiliary relaxation variable \eqref{model:psi} retains its pointwise form invariance at the discrete level.
\begin{theorem}[Discrete density compatibility]\label{thm:invariant-conservation}
The variable-step LRCD scheme \eqref{scheme:init}--\eqref{scheme:main} conserves the discrete density compatibility pointwise in the sense that
	$$
		\Psi^{n}=|U^{n}|^2, \quad 0\leq n \leq N.
	$$
\end{theorem}
\begin{proof} Multiplying \eqref{eq:mass-proof} pointwise by $\overline{\widetilde{U}^{n+1/2}}$, taking the imaginary part,  and applying \eqref{scheme:main-psi}, we obtain
\begin{equation}\label{density:e1}
        \delta_t |U^{n+1}|^2 = -2\lambda\Im\big[\big(\mal{A}_h^{-1}\Lambda_h\widetilde{U}^{n+1/2}\big) \, \overline{\widetilde{U}^{n+1/2}}\big]=\delta_t\Psi^{n+1}.
\end{equation}
Since the initial value satisfies $\Psi^0=|U^0|^2$, the desired conclusion follows directly from \eqref{density:e1}.
\end{proof}

\section{Unconditional optimal-order error estimates}\label{sec:err_estimate}
In this section, we first present the truncation errors of the variable-step LRCD scheme, and then, by employing two novel auxiliary cut-off coefficients (see \eqref{def:cutoff}), we construct a system of auxiliary error equations, which provide the theoretical foundation for both the uniform boundedness and the unconditional optimal-order error estimates of the proposed scheme. Indeed, we are able to demonstrate that the auxiliary error system is equivalent to the original one, from which the desired error estimates follow directly.
     
\subsection{Truncation errors and auxiliary error equations}
Throughout this paper, we make the following regularity assumptions on the solutions to model \eqref{model:sp}:
	\begin{equation}\label{assu:regularity}
		u \in H^{4}\big(0, T; L^{2}(\Omega)\big)  \cap H^{3}\big(0, T; H^{2}(\Omega)\big) \cap W^{1, \infty}\big(0, T; H^{6}(\Omega)\big), \, \phi \in  W^{1, \infty}\big(0, T; H^{6}(\Omega)\big).
	\end{equation}
Furthermore, we assume that there exists a positive constant $\mal{K}$ such that
    \begin{equation}\label{assu:bound}
    	\max _{\eta =\{u, \phi, \psi\}}\big\{\|\eta\|_{L^{\infty}(\Omega \times (0, T))}, \|\partial_{t} \eta\|_{L^{\infty}(\Omega \times (0, T))}\} \leq \mal{K}.
    \end{equation}
	
Let $u^{n}=u(\cdot, t_{n})$, $\psi^{n}=|u(\cdot, t_{n})|^{2}$, and $u^{n+1/2}=u(\cdot, t_{n+1/2})$, $\psi^{n+1/2}=|u(\cdot, t_{n+1/2})|^{2}$, $\phi^{n+1/2}=\phi(\cdot, t_{n+1/2})$ be the exact solutions at $t=t_n$ and $t=t_{n+1/2}$, respectively. Moreover,
define the error functions:
	\begin{gather*}
        e_{u}^{n}=U^{n}-u^{n},\quad e_{\phi}^{n+1/2}=\Phi^{n+1/2}-\phi^{n+1/2}, \quad e_{\psi}^{n}=\Psi^{n}-\psi^{n}, \quad n \ge 0. 
	\end{gather*}
In particular, define $e_\phi^0=\Phi^0-\phi^0$, $e_{u}^{1/2}=U^{1/2}-u^{1/2}$ and $e_{\psi}^{1/2}=\Psi^{1/2}-\psi^{1/2}$. By definition, it holds that $e_u^0= e_{\psi}^0 =0$, and the following error equations hold:
  \begin{equation}\label{err:init-phi}
	\Lambda_he_\phi^0=-r_\phi^0,
   \end{equation}
    \begin{equation}\label{err:init-u-half}
		\mrm{i}e_{u}^{1/2}+\frac{\lambda \tau_1}{4}\mal{A}_{h}^{-1}\Lambda_{h}e_{u}^{1/2}
        =\frac{\tau_1}{4}\Gamma_u^0+\frac{\tau_1}{2}\mal{A}_{h}^{-1}r_{u}^{1/4},
    \end{equation}
    \begin{equation}\label{err:init-psi-half}
	e_{\psi}^{1/2}=|U^{1/2}|^{2}-|u^{1/2}|^{2},
    \end{equation}
    \begin{equation}\label{err:init-phi-half}
	\mal{A}_h^{-1}\Lambda_he_\phi^{1/2}
    =e_\psi^{1/2}-\mal{A}_h^{-1}r_\phi^{1/2},
    \end{equation}
	\begin{equation}\label{err:phi}
		\mal{A}_h^{-1}\Lambda_he_\phi^{n+1/2}
        = \widehat{e}^{n+1/2}_{\psi}
        -\mal{A}_h^{-1}r_\phi^{n+1/2},
	\end{equation}
	\begin{equation}\label{err:u}
        \mrm{i}\delta_{t}e_{u}^{n+1}+\lambda \mal{A}_{h}^{-1}\Lambda_{h}\widetilde{e}_{u}^{n+1/2}=\Gamma_{u}^{n+1/2} + \mal{A}_{h}^{-1}r_{u}^{n+1/2},
	\end{equation}
	\begin{equation}\label{err:psi}
		\delta_te_\psi^{n+1}=\Gamma_\psi^{n+1/2}-r_\psi^{n+1/2},
	\end{equation}
where the truncation errors
    $$
    	\begin{aligned}
			& r_\phi^0=\Lambda_{h} \phi^{0}-\mal{A}_{h} \Delta \phi^{0},\quad r_\phi^{1/2}   =\Lambda_h\phi^{1/2}-\mal{A}_h\Delta\phi^{1/2},\\
			& r_{u}^{1/4}= \mrm{i} \mal{A}_{h}\Big(u_{t}^{1/4}-\frac{u^{1/2}-u^{0}}{{\tau_1}/{2}}\Big)+ \lambda \Big(\mal{A}_{h} \Delta u^{1/4}-\Lambda_{h} \frac{u^{1/2}+u^{0}}{2}\Big) -\mal{A}_{h}\Big(\phi^{1/4} u^{1/4}-\phi^{0} \frac{u^{1/2}+u^{0}}{2}\Big), \\
            & r_\phi^{n+1/2} =\mal{A}_h\big(\psi^{n+1/2}- \widehat{\psi}^{n+1/2}\big) 
             +\big(\Lambda_h\phi^{n+1/2} - \mal{A}_h\Delta\phi^{n+1/2}\big),\quad 1 \leq n \leq N-1,\\
			& r_{u}^{n+1/2} = \mrm{i} \mal{A}_{h}\big(u_{t}^{n+1/2}-\delta_{t} u^{n+1}\big)+\lambda \big(\mal{A}_{h} \Delta u^{n+1/2}-\Lambda_{h} \widetilde{u}^{n+1/2}\big)-\mal{A}_{h}\Big(\phi^{n+1/2}\big(u^{n+1/2}-\widetilde{u}^{n+1/2}\big)\Big), \quad 0 \leq n \leq N-1, \\
			& r_\psi^{n+1/2}=\big(\delta_t\psi^{n+1}-\psi_t^{n+1/2}\big)+2\lambda\Im\Big[(\mal{A}_h^{-1}\Lambda_h\widetilde{u}^{n+1/2})\overline{\widetilde{u}^{n+1/2}}- (\Delta u^{n+1/2})\, \overline{u^{n+1/2}}\Big],\quad 0 \leq n \leq N-1,
        \end{aligned}
    $$
and
    $$
        \begin{aligned}
        & \Gamma_u^0
        =e_\phi^0(u^{1/2}+u^0)+e_\phi^0e_u^{1/2}+\phi^0e_u^{1/2},\\
		&\Gamma_u^{n+1/2}=\Phi^{n+1/2} \widetilde e_u^{n+1/2} + e_\phi^{n+1/2}\widetilde{u}^{n+\frac12} 
        = e_\phi^{n+1/2}\widetilde{U}^{n+1/2}+ \phi^{n+1/2}\widetilde e_u^{n+1/2},  \quad 0 \leq n \leq N-1,\\	&\Gamma_\psi^{n+1/2}=-2\lambda\Im\Big[\big(\mal{A}_h^{-1}\Lambda_h\widetilde{e}_u^{n+1/2}\big)\,\overline{\widetilde{U}^{n+1/2}}\Big]-2\lambda\Im\Big[\big(\mal{A}_h^{-1}\Lambda_h\widetilde{u}^{n+1/2}\big)\, \overline{\widetilde{e}_u^{n+1/2}}\Big], \quad 0 \leq n \leq N-1.
	\end{aligned}
  $$

By a proof analogous to that of Lemma 2.10 in \cite{GFW2026} (see also subsection 3.3 of \cite{ZHOU2025}), we can easily obtain the following truncation error estimate.
	\begin{lemma}\label{lem:truncation-errors}
        Under the regularity assumption \eqref{assu:regularity} on the solutions to model \eqref{model:sp}, there exists a positive constant $C_{0}$, related to $\lambda$, $\kappa$ and the corresponding norms of the exact solutions, such that the following truncation error estimates hold:
		\begin{equation*}
			\begin{aligned}
				& \quad \|r_\phi^0\|+\|r_{\phi}^{1/2}\|\leq C_{0} h^4, \quad \|r_{u}^{1/4}\| \leq C_{0}\big(\tau_1 +h^{4}\big),\\
				& \max \limits_{0 \leq n \leq 	N-1}\|r_{u}^{n+1/2}\| + \max  \limits_{0 \leq n \leq N-1} \|r_{\psi}^{n+1/2}\| + \max \limits_{1 \leq n \leq N-1} \|r_{\phi}^{n+1/2}\| \leq C_{0}\big(\tau^{2}+h^{4}\big),\\
				& \max \limits_{1 \leq n \leq N-1}\|r_{u}^{n+1/2}-r_{u}^{n-1/2}\|  +\max \limits_{2 \leq n \leq N-1}\|r_{\phi}^{n+1/2}-r_{\phi}^{n-1/2}\| \leq C_{0} \tau\big(\tau^{2}+h^{4}\big).\\
			\end{aligned}
		\end{equation*}
	\end{lemma}

In the following, we first present an error analysis for Step 1 of the LRCD scheme.
\begin{lemma}\label{lem:initial-estimates}
Let $\{U^{1}, \Phi^{1/2},\Psi^{1}\}\in \mal{V}_h^\circ \times  \mal{W}_h^\circ \times \mal{W}_h^\circ$ be the solutions of \eqref{scheme:init-phi}--\eqref{scheme:init-psi-one} in the variable-step LRCD scheme. Then there exists a positive constant $C_1$, depending on $C_{\Omega}$, $ C_{0}$, $\lambda$, $\kappa$ and $\mal{K}$, such that
    $$
      \|e_u^1\|  + \|\delta_t e_u^1\| +\|e_\phi^{1/2}\|_1 +\|e_\phi^{1/2}\|_\infty + \|e_\psi^1\| \le C_1(\tau^2+h^4).
    $$
\end{lemma}
\begin{proof} 
First, we establish the estimates for $e_\phi^0$. Taking the discrete inner product of the error equation \eqref{err:init-phi} with $-e_\phi^0$, and then applying Lemmas \ref{lem:poincare} and \ref{lem:lambda-bound} yields
    \begin{equation*}
    	\frac{2}{3}|e_\phi^0|_1^2  \le -(\Lambda_he_\phi^0,e_\phi^0) =(r_\phi^0,e_\phi^0) \le \|r_\phi^0\|\|e_\phi^0\| \leq C_{\Omega}\|r_\phi^0\||e_\phi^0|_1,
    \end{equation*}
which, together with Lemma \ref{lem:truncation-errors} further implies that
    $$
        |e_\phi^0|_1 \leq \frac{3}{2}C_{\Omega} \|r_\phi^0\| \leq \frac{3}{2}C_{\Omega} C_0 h^4 \leq C_1 h^4.
    $$
Combining this with Lemma \ref{lem:poincare}, we obtain
	\begin{equation}\label{conclu:ephi0-L2-H1}
		\|e_\phi^0\|_1\leq C_1 h^4.
	\end{equation}
Moreover, taking the norm $\|\cdot\|$ on both sides of \eqref{err:init-phi} directly gives
    \begin{equation}\label{conclu:ephi0-H2}
        \|\Lambda_he_\phi^0\|=\|r_\phi^0\|\leq C_{0} h^{4}.
    \end{equation}
It then follows from \eqref{conclu:ephi0-L2-H1}, \eqref{conclu:ephi0-H2} and Lemma \ref{lem:discrete-embedding} that
    \begin{equation}\label{conclu:ephi0-inf}
    	\|e_\phi^0\|_\infty\leq C_{\Omega}(\|e_\phi^0\|+\|\Lambda_he_\phi^0\|)\leq C_1 h^4.
    \end{equation}
            
Next, we turn to the estimates for $e_u^{1/2}$ and $e_{\psi}^{1/2}$. Taking the discrete inner product of \eqref{err:init-u-half} with $e_u^{1/2}$ and retaining only the imaginary part, we arrive at
	\begin{equation}\label{eq:u-half-square}
		\|e_{u}^{1/2}\|^2\leq \frac{\lambda \tau_1}{4}\Im\big(\mal{A}_{h}^{-1}\Lambda_{h}e_{u}^{1/2},e_u^{1/2}\big)+ \frac{\tau_1}{4}\Im\big(\Gamma_u^0,e_u^{1/2}\big)+\frac{\tau_1}{2}\Im\big(\mal{A}_h^{-1}r_u^{1/4},e_u^{1/2}\big).
	\end{equation}
In light of the Lemma \ref{lem:compact-selfadjoint-real}, the first item on the right-hand side vanishes. Furthermore, since $\phi^{0}$ and $e_\phi^0$ are real-valued, we have
	\begin{equation}\label{eq:Gamma_u-u0}
		\begin{aligned}					
            \Im\big(\Gamma_u^0,e_u^{1/2}\big) 
            & =\Im(e_\phi^0(u^{1/2}+u^0),e_u^{1/2})+\Im(e_\phi^0e_u^{1/2},e_u^{1/2})+\Im(\phi^0e_u^{1/2},e_u^{1/2}) \\
            & =\Im(e_\phi^0(u^{1/2}+u^0),e_u^{1/2})\leq 2\mal{K} \|e_\phi^0\|\|e_u^{1/2}\|.
		\end{aligned}
	\end{equation}
Substituting \eqref{eq:Gamma_u-u0} into \eqref{eq:u-half-square} and dividing both sides by $\|e_u^{1/2}\|$ yields
    \begin{equation}\label{conclu:euhalf-L2}
    	\|e_{u}^{1/2}\|\leq \frac{\mal{K}\tau_1}{2}\|e_\phi^0\| + \frac{9\tau_1}{8}\|r_u^{1/4}\| \leq C_1 \tau_1(\tau_1+h^{4}),
    \end{equation}
where we have used \eqref{conclu:ephi0-L2-H1}, Lemmas \ref{lem:compact-bound} and \ref{lem:truncation-errors}. Then, combining \eqref{conclu:ephi0-L2-H1}, \eqref{conclu:ephi0-inf} and \eqref{conclu:euhalf-L2} together yields
	\begin{equation}\label{conclu:Gamma-u0}
		\|\Gamma_u^0\|\leq \|e_\phi^0\|\|u^{1/2}+u^0\|_\infty+\|e_\phi^0\|_\infty \|e_u^{1/2}\|+\|\phi^0\|_\infty\|e_u^{1/2}\|\leq C_1(\tau_1+h^4).
	\end{equation}
Applying the operator $\mal{A}_h$ to both sides of \eqref{err:init-u-half} and then taking the norm $\|\cdot\|$, we obtain from \eqref{conclu:euhalf-L2}, \eqref{conclu:Gamma-u0}, and Lemmas \ref{lem:compact-bound} and \ref{lem:truncation-errors} that
	\begin{equation}\label{conclu:euhalf-H2}
		\|\Lambda_{h}e_{u}^{1/2}\|\leq C\big(\tau_1^{-1}\|e_{u}^{1/2}\|+\|\Gamma_{u}^0\|+\|r_{u}^{1/4}\|\big)\leq C_1 \big(\tau_1+h^{4}\big).
	\end{equation}
Therefore, by Lemma \ref{lem:discrete-embedding}, together with \eqref{conclu:euhalf-L2} and \eqref{conclu:euhalf-H2}, we deduce that
	$$
		\|e_{u}^{1/2}\|_{\infty}\leq C_{\Omega}\big(\|e_{u}^{1/2}\|+\|\Lambda_{h}e_{u}^{1/2}\|\big)\leq C_1 \big(\tau_1+h^{4}\big),
	$$
from which it follows that for sufficiently small $\tau$ and $h$,     
	\begin{equation}\label{uniform-bounds:e1}
        \|U^{1/2}\|_{\infty} \le \mal{K}+1.
    \end{equation}
Then, we turn back to \eqref{err:init-psi-half} and use \eqref{assu:bound}, \eqref{conclu:euhalf-L2} and \eqref{uniform-bounds:e1} to see that 
    \begin{equation}\label{conclu:epsihalf-L2}
    	\|e_{\psi}^{1/2}\|\leq (\|u^{1/2}\|_{\infty}+\|U^{1/2}\|_{\infty})\|e_{u}^{1/2}\|\leq C_1\tau_1(\tau_1+h^{4}).
    \end{equation}
	
Finally, we show the main conclusions of the lemma. Applying $\mal{A}_h$ to \eqref{err:init-phi-half} gives
    $$
        \Lambda_h e_\phi^{1/2} = \mal{A}_h e_\psi^{1/2} - r_\phi^{1/2},
    $$
which is in the same structure as \eqref{err:init-phi}. Hence, repeating the argument used for the proof of $e_\phi^0$ and invoking \eqref{conclu:epsihalf-L2}, Lemmas \ref{lem:discrete-embedding}--\ref{lem:compact-bound}, and \ref{lem:lambda-bound}, we obtain
	\begin{equation}\label{conclu:ephihalf-L2-H1-inf}
		\|e_\phi^{1/2}\|_1 + \|e_\phi^{1/2}\|_\infty 
        \leq C_{\Omega}(\|e_\psi^{1/2}\|+\|r_\phi^{1/2}\|)
        \leq C_1(\tau_1^2+h^4).
	\end{equation}
Next, taking the discrete inner product of \eqref{err:u} with $\widetilde{e}_{u}^{1/2}$ for $n=0$, and keeping the imaginary parts of the resulting equation, we obtain from Lemma \ref{lem:compact-selfadjoint-real} that
	\begin{equation*}
		\|e_{u}^{1}\|^2-\|e_{u}^{0}\|^2 = 2 \tau_{1} \Im(\Gamma_u^{1/2}, \widetilde{e}_{u}^{1/2}) + 2 \tau_{1} \Im(\mal{A}_{h}^{-1}r_{u}^{1/2},\widetilde{e}_{u}^{1/2}).
	\end{equation*}
By the Cauchy-Schwarz inequality, the definition of $\Gamma_u^{1/2}$ and the fact that $e_{u}^0=0$, we have
    \begin{equation}\label{eq:eu1}
            \| e_u^1 \|  \leq C \tau_1 \big(\| e_\phi^{1/2} \| + \| r_u^{1/2} \|\big)
            \leq C_1\tau_1(\tau_1^2+h^4).
	\end{equation}
where \eqref{conclu:ephihalf-L2-H1-inf}, Lemmas \ref{lem:compact-bound} and \ref{lem:truncation-errors} have been applied. Consequently, we also obtain 
	\begin{equation}\label{eq:dteu1}
        \|\delta_te_u^1\|=\tau_1^{-1}\|e_u^1\|\leq C_1(\tau_1^2+h^4).
    \end{equation}      
Lastly, according to Theorem \ref{thm:invariant-conservation}, we have $e_{\psi}^1=\Psi^1-\psi^1=|U^1|^2-|u^1|^2$. Similarly to \eqref{conclu:epsihalf-L2}, we thus obtain
    \begin{equation}\label{conclu:epsi1-L2}
        \|e_{\psi}^1\|\leq(\|u^1\|_{\infty}+\|U^1\|_{\infty})\|e_{u}^1\|\leq C_1 \tau_1 (\tau_1^2+h^{4}).
    \end{equation}
Therefore, the proof is completed following \eqref{conclu:ephihalf-L2-H1-inf}--\eqref{conclu:epsi1-L2}.
\end{proof}
    
To derive unconditional optimal-order error estimates for the proposed scheme while circumventing the difficulties arising from the requirement of $L^\infty$-norm bounds on the numerical solutions, we construct an auxiliary error system corresponding to the original error equations \eqref{err:phi}--\eqref{err:psi}, by introducing specially defined cut-off coefficients. Specifically, let $\{\eta_u^{n}, \eta_{\phi}^{n+1/2}, \eta_{\psi}^{n}\} \in \mal{V}_h^\circ \times  \mal{W}_h^\circ \times \mal{W}_h^\circ$ be the solutions of the following auxiliary linear compact difference error equations (A-LCDE) for $1 \leq n \leq N-1$:
	\begin{equation}\label{aerr:phi}
       \mal{A}_h^{-1}\Lambda_h\eta_\phi^{n+1/2}
        =\widehat{\eta}^{n+1/2}_{\psi}-\mal{A}_h^{-1}r_\phi^{n+1/2},
	\end{equation}
	\begin{equation}\label{aerr:u}
		\mrm{i}\delta_{t}\eta_{u}^{n+1}     +\lambda \mal{A}_{h}^{-1}\Lambda_{h} \widetilde{\eta}_{u}^{n+1/2} =\mal{N}_{u}^{n+1/2} + \mal{A}_{h}^{-1}r_{u}^{n+1/2},
	\end{equation}
    \begin{equation}\label{aerr:psi}
		\delta_t\eta_\psi^{n+1}=\mal{N}_{\psi}^{n+1/2}-r_\psi^{n+1/2},
	\end{equation}
with $\eta_{u}^{0}=e_{u}^{0}=0$, $\eta_{\psi}^{0}=e_{\psi}^{0}=0$, $\eta_\phi^{1/2}=e_\phi^{1/2}$, $\eta_{\psi}^{1/2}=e_{\psi}^{1/2}$, $\eta_{u}^{1}=e_{u}^{1}$, and $\eta_{\psi}^{1}=e_{\psi}^{1}$. Here
	\begin{gather*}
		\mal{N}_{u}^{n+1/2}=\Phi_\alpha^{n+1/2} \alpha_u \widetilde\eta_u^{n+1/2} + \alpha_\phi \eta_\phi^{n+1/2}\widetilde{u}^{n+1/2},\\
        \mal{N}_{\psi}^{n+1/2}=-2\lambda\Im\Big[\big(\mal{A}_h^{-1}\Lambda_h\big(\alpha_u\widetilde{\eta}_u^{n+1/2}\big)\big)\overline{\widetilde{U}_{\alpha}^{n+1/2}}\Big]-2\lambda\Im\Big[\big(\mal{A}_h^{-1}\Lambda_h\widetilde{u}^{n+1/2}\big)\overline{\alpha_u\widetilde{\eta}_u^{n+1/2}}\Big], 
	\end{gather*}
with $U_\alpha^{n}=u^{n} + \alpha_u\eta_u^{n}$, $\Phi_\alpha^{n+1/2}=\phi^{n+1/2} + \alpha_\phi\eta_\phi^{n+1/2}$, and the cut-off coefficients are defined by
	\begin{equation}\label{def:cutoff} 
        \alpha_{u}=\min\Big\{\frac{1}{\max_{1\le n\le N}\|\eta_{u}^{n}\|_{\infty}+\epsilon}, 1\Big\},\quad \alpha_{\phi}=\min\Big\{\frac{1}{\max_{1\le n\le N-1}\|\eta_{\phi}^{n+1/2}\|_{\infty}+\epsilon}, 1\Big\},
	\end{equation}
for a given small positive constant $0<\epsilon \ll 1 $. Consequently,
	\begin{equation}\label{auxiliary-bounds:e0}
		\|\alpha_{u}\eta_{u}^{n}\|_{\infty}\leq1, \quad\| \alpha_{\phi}\eta_{\phi}^{n+1/2}\|_{\infty}\leq1. 
	\end{equation}
Moreover, the auxiliary variable satisfies the uniform bounds
	\begin{equation}\label{auxiliary-bounds:e1}
		\| U_{\alpha}^{n}\|_{\infty}\leq \mal{K}+1, \quad \|\Phi_{\alpha}^{n+1/2}\|_{\infty}\leq \mal{K}+1,
	\end{equation}
which will be frequently used in the subsequent error analysis.
    
\begin{remark} 
Note that the auxiliary errors  $\eta_u^1=e_u^1$, $\eta_\psi^1=e_\psi^1$, and $\eta_\phi^{1/2}=e_\phi^{1/2}$. Hence, Lemma~\ref{lem:initial-estimates} immediately gives
    \begin{equation}\label{conclu:auxiliary-first-level}  
       \|\eta_u^1\|  + \|\delta_t\eta_u^1\| + \|\eta_\phi^{1/2}\|_1 +\|\eta_\phi^{1/2}\|_\infty + \|\eta_\psi^1\| \leq C_1(\tau^2+h^4).
    \end{equation}  
Moreover, due to \eqref{uniform-bounds:e1}, we have
    \begin{equation}\label{conclu:Gammau-half}
        \|\Gamma_u^{1/2}\|\leq \|\phi^{1/2}\|_{\infty}\|\widetilde e_u^{1/2}\|+\|e_\phi^{1/2}\|\|\widetilde{U}^{1/2}\|_{\infty}\leq C_1(\tau^2+h^4).
    \end{equation}
\end{remark}

\subsection{$H^1$-norm error estimate}
In this subsection, we aim to establish the unconditional $H^1$-norm error estimates for the variable-step LRCD scheme. The proof relies crucially on the corresponding error estimates for the auxiliary error system A-LCDE, as well as the equivalence between the auxiliary error system \eqref{aerr:phi}--\eqref{aerr:psi} and the original error equations \eqref{err:phi}--\eqref{err:psi}  for $n=1,\dots, N-1$. 

With the starting error estimates of Lemma \ref{lem:initial-estimates} at hand, we first derive the $L^2$-norm error bounds for the auxiliary error system A-LCDE. 
\begin{theorem}[$L^2$-norm error estimates for the auxiliary system]\label{thm:L2-convergence} Under the regularity assumptions \eqref{assu:regularity}--\eqref{assu:bound}, there exist positive constants $C_*$ and $\tau_*$, depending on $C_\Omega$, $C_0$, $C_1$, $\lambda$, $\kappa$, $\mal K$, $T$, and the norms of the exact solutions, such that for $\tau \leq \tau_*$,
    \begin{equation*}
		\max_{1\leq n\leq N}\big(\|\eta_u^{n}\|+\|\delta_t\eta_u^{n}\|+\|\eta_\psi^{n}\|+\|\eta_\phi^{n-1/2}\|_1+\|\eta_\phi^{n-1/2}\|_{\infty}\big)\leq C_*(\tau^2+h^4).
	\end{equation*}
\end{theorem}
\begin{proof} For clarity, the proof is divided into five parts.

\paragraph{\indent \bf Part 1. Estimate for $\eta_{\phi}^{n+1/2}$} Applying $\mal{A}_h$ to both sides of \eqref{aerr:phi} yields
    \begin{equation}\label{eq:etaphi-H2}
		\Lambda_h\eta_\phi^{n+1/2}=\mal{A}_h \widehat{\eta}^{n+1/2}_{\psi}
        -r_\phi^{n+1/2},\quad 1\leq n\leq N-1.
	\end{equation}
Taking the discrete inner product of \eqref{eq:etaphi-H2} with $-\eta_\phi^{n+1/2}$, and applying Lemmas \ref{lem:poincare} and \ref{lem:lambda-bound}, we obtain
    \begin{equation*}
       \begin{aligned}
        \frac{2}{3}|\eta_\phi^{n+1/2}|_1^2  
          &\leq -(\Lambda_h\eta_\phi^{n+1/2}, \eta_\phi^{n+1/2}) 
          = -(\mal{A}_h \widehat{\eta}^{n+1/2}_{\psi}
            - r_\phi^{n+1/2}, \eta_\phi^{n+1/2}) \\
          & \leq C \big(\|\widehat{\eta}^{n+1/2}_{\psi}\| +  \| r_\phi^{n+1/2}\|) |\eta_\phi^{n+1/2}|_1,
            \end{aligned}
    \end{equation*}
which, further together with Lemmas \ref{lem:poincare}, \ref{lem:compact-bound} and \ref{lem:truncation-errors} implies 
	\begin{equation}\label{conclu:etaphi-H1}
		\|\eta_\phi^{n+1/2}\|_1\leq C \big(\|\eta_\psi^{n}\| + \|\eta_\psi^{n-1}\|+ \tau^2 +h^4).
	\end{equation}
Repeating the argument used in the derivation of \eqref{conclu:ephi0-inf},  we obtain
	\begin{equation}\label{conclu:etaphi-inf}
		\|\eta_\phi^{n+1/2}\|_\infty \leq C_{\Omega}(\|\eta_\phi^{n+1/2}\| + \|\Lambda_h \eta_\phi^{n+1/2}\|)
        \leq C \big(\|\eta_\psi^{n}\|+\|\eta_\psi^{n-1}\|+\tau^2+h^4).
	\end{equation}
In particular, setting $n=1$ in \eqref{conclu:etaphi-H1} and \eqref{conclu:etaphi-inf}, and using $\eta_\psi^0=0$ together with \eqref{conclu:auxiliary-first-level}, gives
    \begin{equation}\label{conclu:etaphi-3-2}
        \|\eta_\phi^{3/2}\|_1+\|\eta_\phi^{3/2}\|_\infty \leq C (\|\eta_{\psi}^1\| + \|\eta_{\psi}^0\|+\tau^2+h^4) \leq C_2 (\tau^2+h^4).
	\end{equation}    
    
Furthermore, taking the difference of \eqref{eq:etaphi-H2} between two adjacent time levels yields
 \begin{equation*}
	\Lambda_{h}\big(\eta_{\phi}^{n+1/2}-\eta_{\phi}^{n-1/2}\big)
    =\mal{A}_{h} \big( \widehat{\eta}^{n+1/2}_{\psi}-\widehat{\eta}^{n-1/2}_{\psi} \big)
    -\big(r_\phi^{n+1/2}-r_\phi^{n-1/2}\big),  \quad 2\leq n\leq N-1.
	\end{equation*}
Taking the discrete inner product with $-(\eta_{\phi}^{n+1/2}-\eta_{\phi}^{n-1/2})$ and proceeding analogously, we obtain
	\begin{equation}\label{eq:diff-etaphi}
		\|\eta_{\phi}^{n+1/2}-\eta_{\phi}^{n-1/2}\|_1  
          \leq C\big(\|\eta_\psi^{n}-\eta_\psi^{n-1}\|+\|\eta_\psi^{n-1}-\eta_\psi^{n-2}\|\big) 
             +C \tau(\tau^2+h^4).
	\end{equation}

\paragraph{\indent \bf Part 2. Estimate for  $\eta_u^n$}  Taking the discrete inner products of \eqref{aerr:u} with $\widetilde{\eta}_{u}^{n+1/2}$ and then taking the imaginary part. Analogously to the derivation of \eqref{conclu:euhalf-L2}, it follows from \eqref{auxiliary-bounds:e1}, \eqref{conclu:etaphi-inf}, Lemmas \ref{lem:compact-bound}, \ref{lem:compact-selfadjoint-real}, and \ref{lem:truncation-errors} that
	$$
		\|\eta_{u}^{n+1}\|-\|\eta_{u}^{n}\| 
        \leq C\tau_{n+1} (\|\eta_{\phi}^{n+1/2}\|+ \|r_{u}^{n+1/2}\|) \leq C \tau_{n+1}\big(\|\eta_{\psi}^{n}\|+\|\eta_{\psi}^{n-1}\|\big)+C \tau_{n+1}(\tau^{2}+h^{4}),
	$$
where we have used the estimate
	\begin{equation*}
		\begin{aligned}					
            \Im\big(\mal{N}_{u}^{n+1/2},\widetilde{\eta}_{u}^{n+1/2}\big) 
            & =\Im(\Phi_\alpha^{n+1/2} \alpha_u \widetilde\eta_u^{n+1/2},\widetilde{\eta}_{u}^{n+1/2})
                 +\Im(\alpha_\phi \eta_\phi^{n+1/2}\widetilde{u}^{n+1/2},\widetilde{\eta}_{u}^{n+1/2}) \\
            & =\Im(\alpha_\phi \eta_\phi^{n+1/2}\widetilde{u}^{n+1/2},\widetilde{\eta}_{u}^{n+1/2})
            \leq \mal{K} \|\eta_\phi^{n+1/2}\| \big(\|\eta_{u}^{n+1}\|+\|\eta_{u}^{n}\|\big).
		\end{aligned}
	\end{equation*}      
Summing over $n$ from $1$ to $m$ ($1\leq m\leq N-1$) and using \eqref{conclu:auxiliary-first-level}, we obtain
	\begin{equation}\label{conclu:etau-L2}
		\|\eta_{u}^{m+1}\|\leq C \sum_{n=1}^m\tau_{n+1}\|\eta_\psi^{n}\|+C(\tau^2+h^4).	
	\end{equation}
In particular, setting $m=1$ in \eqref{conclu:etau-L2} and using \eqref{conclu:auxiliary-first-level} yields
    \begin{equation}\label{conclu:etau2-L2}
    		\|\eta_u^2\| \leq C_2 (\tau^2+h^4).
	\end{equation}
    
\paragraph{\indent \bf Part 3. Estimate for $\eta_{\psi}^n$} Taking the norm $\|\cdot\|$ on both sides of \eqref{aerr:psi} gives
    \begin{equation}\label{eq:deltaeta-psi-L2}		
      \|\eta_\psi^{n+1}-\eta_\psi^{n}\|= \tau_{n+1}\|\delta_t\eta_\psi^{n+1}\|   
        \leq \tau_{n+1} \bigl(\|\mal{N}_{\psi}^{n+1/2}\| + \|r_\psi^{n+1/2}\| \bigr),
	\end{equation}
where, by definition and using \eqref{auxiliary-bounds:e1}, we have
   \begin{gather}
        \|\mal{N}_{\psi}^{n+1/2}\| \leq 2 \lambda(\mal{K}+1)\|\mal{A}_h^{-1}\Lambda_h\widetilde{\eta}_u^{n+1/2}\|+C \bigl(\|\eta_u^{n+1}\| +\|\eta_u^{n}\| \bigr),\label{eq:Npsi}\\
        \|\mal{N}_{u}^{n+1/2}\| \leq C \bigl(\|\eta_{\phi}^{n+1/2}\| + \|\eta_u^{n+1}\|+\|\eta_u^{n}\|\bigr).\label{eq:Nu}
    \end{gather}    
Moreover, from \eqref{aerr:u} we obtain the equivalent identity
    $$
        \mal{A}_{h}^{-1}\Lambda_{h}\widetilde{\eta}_{u}^{n+1/2} =\lambda^{-1}\big(\mal{N}_{u}^{n+1/2} +\mal{A}_{h}^{-1}r_{u}^{n+1/2} -\mrm{i}\delta_{t}\eta_{u}^{n+1}\big).
    $$
Substituting this into \eqref{eq:Npsi} and using \eqref{conclu:etaphi-H1} and \eqref{eq:Nu}, we deduce
    \begin{equation}\label{conclu:Npsi-L2}
        	\|\mal{N}_{\psi}^{n+1/2}\| 
         \leq 2 (\mal{K}+1)\|\delta_t\eta_u^{n+1}\|+C\bigl(\|\eta_{\phi}^{n+1/2}\|+\|\eta_u^{n+1}\|+\|\eta_u^{n}\|+\|r_{u}^{n+1/2}\|\bigr).
    \end{equation} 
Now, inserting \eqref{eq:Npsi}--\eqref{conclu:Npsi-L2} into \eqref{eq:deltaeta-psi-L2}, and applying Lemma \ref{lem:truncation-errors}, yields
\begin{equation}\label{eq:diff-etapsi}
	 \|\eta_\psi^{n+1}-\eta_\psi^{n}\| 
    \leq 2(\mal{K}+1)\tau_{n+1}\|\delta_t\eta_u^{n+1}\|
     +C \tau_{n+1}\big( \sum_{\ell=0}^{1} (\|\eta_\psi^{n-\ell}\| +\|\eta_u^{n+1-\ell}\|)  +\tau^2+h^4 \big),
	\end{equation}
for $1\leq n\leq N-1$.    

Since $\eta_\psi^{m+1}=\eta_\psi^1+\sum_{n=1}^m\big(\eta_\psi^{n+1}-\eta_\psi^{n}\big)$, it follows from \eqref{conclu:auxiliary-first-level} and \eqref{eq:diff-etapsi} that
    \begin{equation}\label{conclu:etapsi-L2}
        \|\eta_\psi^{m+1}\|\leq 
        C_{\psi}\tau_{m+1}\|\delta_t\eta_u^{m+1}\|+C \sum_{n=1}^m\tau_{n+1}\big(\|\eta_\psi^{n}\|+\|\eta_u^{n}\|+\|\delta_t\eta_u^{n}\|\big)+C(\tau^2+h^4), 
    \end{equation}   
with $ C_{\psi}=2(\mal{K}+1)$. In particular, for $m=1$, \eqref{conclu:etapsi-L2} combined with \eqref{conclu:etaphi-3-2} and \eqref{conclu:etau2-L2} gives
    \begin{equation}\label{eq:etapsi-2}
      \|\eta_\psi^{2}\|   
      \leq C_{\psi} \tau_{2}\|\delta_t\eta_u^{2}\| +C (\tau^2+h^4). 
    \end{equation}
    
    To finish the proof of \eqref{eq:etapsi-2}, we first set $n=1$ in \eqref{eq:Nu}; it then follows from \eqref{conclu:auxiliary-first-level},  \eqref{conclu:etaphi-3-2} and \eqref{conclu:etau2-L2} that
	\begin{equation}\label{conclu:Nu-3-2}
		\|\mal{N}_u^{3/2}\|\leq C(\|\eta_\phi^{3/2}\| + \|\eta_u^1\| +\| \eta_u^2\|) \leq C_2 (\tau^2+h^4).
	\end{equation}
Next, note that the initial auxiliary errors are given by $\eta_u^i=e_u^i$ for $i=0,1$. Subtracting \eqref{err:u} for $n=0$ from \eqref{aerr:u} for $n=1$, we obtain
    $$
     \mal{T}_h^2\delta_t \eta_u^2
     =\mal{S}_h^1 \delta_t \eta_u^1 - \mrm{i}\,\big[\mal{N}_u^{3/2}-\Gamma_u^{1/2}+\mal{A}_h^{-1}\big(r_u^{3/2}-r_u^{1/2})\big],
    $$
or equivalently,
    $$
        \delta_t \eta_u^2=\mal{B}_h^{2,1} \delta_t \eta_u^1
        - \mrm{i}\, (\mal{T}_h^2)^{-1}\big(\mal{N}_u^{3/2}- \Gamma_u^{1/2}+\mal{A}_h^{-1}\big(r_u^{3/2}-r_u^{1/2})\big).
    $$
Thus, from \eqref{conclu:auxiliary-first-level},  \eqref{conclu:Gammau-half}, \eqref{conclu:Nu-3-2} and Lemmas \ref{lem:single-step-operator} and \ref{lem:truncation-errors}, we conclude that
    \begin{equation}\label{conclu:delta-etau2}
        \|\delta_t \eta_u^2\|\leq \kappa \|\delta_t \eta_u^1\|+\|\mal{N}_u^{3/2}\|+\|\Gamma_u^{1/2}\|+\frac{9}{4}\|r_u^{3/2}\|+\frac{9}{4}\|r_u^{1/2}\| \leq C_2 (\tau^2+h^4).
    \end{equation}
Substituting \eqref{conclu:delta-etau2} into \eqref{eq:etapsi-2} yields
    \begin{equation}\label{conclu:etapsi-2}
        \|\eta_\psi^{2}\|\leq C_2 (\tau^2+h^4). 
    \end{equation}
    
\paragraph{\indent \bf Part 4. Estimate for $\delta_t \eta_u^n$} Note that
    \begin{equation}\label{eq:diff-etau-half}
    	\widetilde{\eta}_u^{n+1/2}-\widetilde{\eta}_u^{n-1/2}=\frac{\tau_{n+1}}{2}\delta_t\eta_u^{n+1}+\frac{\tau_n}{2}\delta_t\eta_u^{n}.
    \end{equation}
Then, by taking the difference of \eqref{aerr:u} between two adjacent time levels and using \eqref{eq:diff-etau-half} yields  
    \begin{equation*}
    	\delta_t\eta_u^{n+1}=\mal{B}_h^{n+1,n}\delta_t\eta_u^{n}
           -\mrm{i} (\mal{T}_h^{n+1})^{-1}\big[ (\mal{N}_{u}^{n+1/2}-\mal{N}_{u}^{n-1/2})+\mal{A}_{h}^{-1}(r_{u}^{n+1/2}-r_{u}^{n-1/2})\big],
    \end{equation*}
for $2 \leq n \leq N-1$. Furthermore, a straightforward induction gives
	\begin{equation*}
        \delta_t\eta_u^{m+1}=\mal{B}_{m,2}\delta_t\eta_u^2-i\sum_{n=2}^m\mal{B}_{m,n+1}(\mal{T}_h^{n+1})^{-1}\big[ (\mal{N}_{u}^{n+1/2}-\mal{N}_{u}^{n-1/2})+\mal{A}_{h}^{-1}(r_{u}^{n+1/2}-r_{u}^{n-1/2})\big], 
	\end{equation*}
    for $m \ge 2$. Consequently, we have
	\begin{equation}\label{eq:delta-etau-2}
		\|\delta_t\eta_u^{m+1}\|\leq \kappa \|\delta_t\eta_u^2\|+ \kappa \sum_{n=2}^m\big(\|\mal{N}_{u}^{n+1/2}-\mal{N}_{u}^{n-1/2}\|+ \frac{9}{4}\|r_{u}^{n+1/2}-r_{u}^{n-1/2}\|\big),
	\end{equation}
    where Lemmas \ref{lem:compact-bound}, \ref{lem:single-step-operator}--\ref{lem:multi-step-operator} have been invoked.
    
Next, we pay attention to the estimate of $\|\mal{N}_{u}^{n+1/2}-\mal{N}_{u}^{n-1/2}\|$. By definition, the term $ \mal{N}_{u}^{n+1/2}-\mal{N}_{u}^{n-1/2} $ can be split as
	$$
		\begin{aligned}
		      \mal{N}_{u}^{n+1/2}-\mal{N}_{u}^{n-1/2} 
            &= \big[\Phi_\alpha^{n+1/2}(\alpha_u\widetilde{\eta}_u^{n+1/2}-\alpha_u\widetilde{\eta}_u^{n-1/2})\big]
             + \big[(\Phi_\alpha^{n+1/2}-\Phi_\alpha^{n-1/2})\alpha_u\widetilde{\eta}_u^{n-1/2} \big]\\
            &\quad + \big[(\alpha_\phi\eta_\phi^{n+1/2}-\alpha_\phi\eta_\phi^{n-1/2})\widetilde{u}^{n+1/2}\big]
            + \big[(\widetilde{u}^{n+1/2}-\widetilde{u}^{n-1/2})\alpha_\phi\eta_\phi^{n-1/2}\big] =: \sum_{j=1}^4 \mal{I}_{j}.
		\end{aligned}
	$$  
In the following,  we will estimate these four terms, individually. For the first term, it follows from \eqref{auxiliary-bounds:e1} and \eqref{eq:diff-etau-half} that
    \begin{equation*}
        \|\mal{I}_{1}\| \leq \|\Phi_\alpha^{n+1/2}\|_\infty \big\|\widetilde{\eta}_u^{n+1/2}-\widetilde{\eta}_u^{n-1/2}\big\| \leq \frac{\mal{K}+1}{2} \bigl(\tau_{n+1} \|\delta_t\eta_u^{n+1}\| + \tau_n \|\delta_t\eta_u^{n}\|\bigr).
    \end{equation*}
For the second term, by definition and combining \eqref{eq:diff-etaphi} and \eqref{eq:diff-etapsi} together with the bounds \eqref{auxiliary-bounds:e0}--\eqref{auxiliary-bounds:e1}, we obtain
    \begin{equation*}
        \begin{aligned}
            \|\mal{I}_{2}\| 
            &\leq \|\phi^{n+1/2}-\phi^{n-1/2}\|_\infty \|\widetilde{\eta}_u^{n-1/2}\|+ \|\eta_\phi^{n+1/2}-\eta_\phi^{n-1/2}\| \|\alpha_u\widetilde{\eta}_u^{n-1/2}\|_\infty\\
            & \leq C \tau_{n+1}(\|\eta_u^{n}\|+\|\eta_u^{n-1}\|)+C\big(\|\eta_\psi^{n}-\eta_\psi^{n-1}\|+\|\eta_\psi^{n-1}-\eta_\psi^{n-2}\|\big) +C \tau(\tau^2+h^4)\\
            &\leq C \tau_{n+1} \Big( \sum_{\ell=0}^{2}\|\eta_u^{n-\ell}\| + \sum_{\ell=0}^{1}\|\delta_t\eta_u^{n-\ell}\|+ \sum_{\ell=1}^{3}\|\eta_\psi^{n-\ell}\|\Big)
             +C \tau(\tau^2+h^4), \quad n \ge 3,
        \end{aligned}
    \end{equation*}
  where the case $n=2$ is also covered by adopting the convention $\eta_{\psi}^{-1}=0$.
Similarly, the third term can be estimated by \eqref{eq:diff-etaphi} and \eqref{eq:diff-etapsi} that
    \begin{equation*}
        \begin{aligned}
            \|\mal{I}_{3}\|
            & \leq \|\widetilde{u}^{n+1/2}\|_\infty \|\eta_\phi^{n+1/2}-\eta_\phi^{n-1/2}\|\\
            & \leq C \tau_{n+1} \Big( \sum_{\ell=0}^{2}\|\eta_u^{n-\ell}\| + \sum_{\ell=0}^{1}\|\delta_t\eta_u^{n-\ell}\|+ \sum_{\ell=1}^{3}\|\eta_\psi^{n-\ell}\|\Big)
             +C \tau(\tau^2+h^4).
        \end{aligned}
    \end{equation*}
For the last term, applying \eqref{conclu:etaphi-H1} together with the bound \eqref{auxiliary-bounds:e0} gives
    \begin{equation*}
        \|\mal{I}_{4}\|\leq  \|\widetilde{u}^{n+1/2} -\widetilde{u}^{n-1/2}\|_\infty \|\eta_\phi^{n-1/2}\|\leq C\tau_{n+1} \big( \|\eta_\psi^{n-1}\| + \|\eta_\psi^{n-2}\|\big) + C\tau(\tau^2+h^4). 
    \end{equation*}

Therefore, substituting the estimates $\mal{I}_{1}$--$\mal{I}_{4}$ into \eqref{eq:delta-etau-2}, and applying \eqref{conclu:delta-etau2} together with Lemma \ref{lem:truncation-errors}, we obtain
    \begin{equation}\label{conclu:delta-etau-L2}
		\|\delta_t\eta_u^{m+1}\|\leq C_{\delta} \tau_{m+1}\|\delta_t\eta_u^{m+1}\|+C \sum_{n=2}^m\tau_{n+1}\big(\|\eta_u^{n}\|+\|\eta_\psi^{n}\|+\|\delta_t\eta_u^{n}\|\big)+C (\tau^2+h^4),
	\end{equation}
    for $ 2\leq m\leq N-1$, where the constant 
    $C_{\delta}=\frac{\kappa(\mal{K}+1)}{2}$.
    
\paragraph{\indent \bf Part 5. Discrete Gronwall's inequality}
 Denote $\gamma^{n}=\|\eta_u^{n}\|+\|\eta_\psi^{n}\|+\|\delta_t\eta_u^{n}\|$ for $1\leq n\leq N$. 
 In particular, it follows from \eqref{conclu:auxiliary-first-level}, \eqref{conclu:etaphi-3-2}, \eqref{conclu:etau2-L2}, \eqref{conclu:delta-etau2} and \eqref{conclu:etapsi-2} that
\begin{equation}\label{conclu:gamma12}
    \gamma^1 \leq C_1(\tau^2+h^4),\quad \gamma^2 \leq C_2(\tau^2+h^4). 
\end{equation}

Next, we infer from \eqref{conclu:etau-L2}, \eqref{conclu:etapsi-L2} and \eqref{conclu:delta-etau-L2} that
	\begin{equation*}
		\gamma^{m+1} \leq  C_3 \tau_{m+1}\gamma^{m+1} + C \sum_{n=2}^{m}\tau_{n+1}\gamma^n +C(\tau^2+h^4), \quad 2\leq m\leq N-1,
	\end{equation*}
where the constant $ C_3= C_{\psi} + C_{\delta} = \frac{\kappa+4}{2}(\mal{K}+1) $. Therefore, for $\tau \leq \tau_*=\frac{1}{2C_3}$ small enough, the application of the discrete Gronwall’s inequality leads to
	\begin{equation*}
		\gamma^{m+1}\leq C_{*}(\tau^2+h^4), \quad 2\leq m\leq N-1.
	\end{equation*}
Combining this with \eqref{conclu:etaphi-H1}--\eqref{conclu:etaphi-inf} and \eqref{conclu:gamma12} yields the desired result.
\end{proof}

Next, we establish the equivalence between the auxiliary error equation and the original error equation, as well as the uniform boundedness of the numerical solutions. According to the definition (see \eqref{def:cutoff}), it is sufficient to prove that $\|\eta_u^n\|_\infty\leq 1-\epsilon$ and $\|\eta_\phi^{n-1/2}\|_\infty\leq 1-\epsilon$ hold for all $1\leq n\leq N$. In this case, we have $\alpha_u=\alpha_\phi \equiv 1$ and $U_\alpha^{n}=U^{n}$, $\Phi_\alpha^{n+1/2}=\Phi^{n+1/2}$, such that all cut-off terms reduce to their unmodified forms. 

\begin{theorem}[Boundedness of the solutions of the LRCD scheme]\label{thm:Equivalence and uniform boundedness}
Under the regularity assumptions \eqref{assu:regularity}--\eqref{assu:bound}, for sufficiently small $\tau$ and $h$, the A-LCDE error system \eqref{aerr:phi}--\eqref{aerr:psi} is equivalent to the original error system \eqref{err:phi}--\eqref{err:psi}. Moreover, the solutions of the variable-step LRCD scheme are uniformly bounded in the sense that
   \begin{equation}\label{Numerical-solution-bounded}
        \max_{1\leq n\leq N}\|U^{n}\|_\infty\leq\mal{K}+1,~~  \max_{1\leq n\leq N}\|\Phi^{n-1/2}\|_\infty\leq  \mal{K}+1.
    \end{equation}
\end{theorem}
\begin{proof} We first establish the bound for $\eta_{\phi}$. It follows directly from Theorem \ref{thm:L2-convergence} that 
\begin{equation}\label{conclu:uniform_ephi}
		\max_{1\leq n\leq N}\|\eta_{\phi}^{n-1/2}\|_{\infty}\leq  C_*(\tau^2+h^4)\leq 1-\epsilon
\end{equation}
    holds for sufficiently small $\tau$ and $h$.
    
We next turn to the uniform bound for $\eta_u$, considering two distinct cases for the relationship between $\tau$ and $h$. First, suppose that $\tau \leq h $. By the discrete inverse inequality together with the result from Theorem \ref{thm:L2-convergence}, for sufficiently small $\tau$ and $h$, we have
\begin{equation}\label{conclu:uniform_eu:1}
		\|\eta_{u}^{n}\|_{\infty}\leq C_{inv}h^{-1}\|\eta_{u}^{n}\|\leq C_{inv}C_* h^{-1}(\tau^2+h^4)\leq C(\tau+h^{3})\leq 1-\epsilon.
\end{equation}
On the other hand, if $\tau>h$, applying the operator $\mal{A}_h$ to \eqref{aerr:u}, and using the results in \eqref{eq:Nu}, Lemmas \ref{lem:compact-bound}, \ref{lem:truncation-errors}, and Theorem \ref{thm:L2-convergence}, we obtain
\begin{equation*}
		 \|\Lambda_{h}\widetilde{\eta}_{u}^{n+1/2}\|			
          \leq \lambda^{-1}\big(\|\mal{A}_{h}\delta_{t}\eta_{u}^{n+1}\|+\|\mal{A}_{h}\mal{N}_{u}^{n+1/2}\|+\|r_{u}^{n+1/2}\| \big)
			 \leq C_*(\tau^{2}+h^{4}).
\end{equation*}
Therefore, it follows from Lemma  \ref{lem:discrete-embedding}  and Theorem \ref{thm:L2-convergence} that
\begin{equation*}
		\|\widetilde{\eta}_u^{n+1/2}\|_\infty\leq C_{\Omega}(\|\widetilde{\eta}_u^{n+1/2}\|+\|\Lambda_{h}\widetilde{\eta}_{u}^{n+1/2}\|) \leq C_* (\tau^2+h^4).
\end{equation*}
Since $\eta_u^{n+1}=2\tilde{\eta}_u^{n+1/2}-\eta_u^{n}$ and $\eta_u^0=0$, an induction argument then yields
	\begin{equation}\label{conclu:uniform_eu:2}
		\|\eta_{u}^{n}\|_{\infty} \leq 2\sum_{\ell=0}^{n-1}\|\widetilde{\eta}_u^{\ell+1/2}\|_\infty \leq C_{*}\tau^{-1}(\tau^2+h^{4}) \leq C_{*}(\tau+h^{3}) \leq 1-\epsilon. 
	\end{equation}
Hence, \eqref{def:cutoff} together with \eqref{conclu:uniform_ephi}, \eqref{conclu:uniform_eu:1}, and \eqref{conclu:uniform_eu:2} implies that $\alpha_{u}=\alpha_{\phi} \equiv 1$, and consequently, the auxiliary error equations \eqref{aerr:phi}--\eqref{aerr:psi} are indeed the original error equations \eqref{err:phi}--\eqref{err:psi}. Therefore, we have $\eta_\phi^{n+1/2}=e_\phi^{n+1/2}$, $\eta_u^{n+1}=e_u^{n+1}$, $\eta_\psi^{n+1}=e_\psi^{n+1} $, and hence, Theorem \ref{thm:L2-convergence} shows that
	\begin{equation}\label{conclu:original-error-L2}
		\begin{aligned}
			& \max_{1\leq n\leq N}(\|e_{u}^{n}\|+\|\delta_{t}e_{u}^{n}\|+\|e_{\phi}^{n-1/2}\|_1+\|e_{\phi}^{n-1/2}\|_{\infty}+\|e_{\psi}^{n}\|)\leq C_{*}(\tau^{2}+h^{4}), \\
			& \max_{1\leq n\leq N}\|e_{u}^{n}\|_{\infty}\leq1-\epsilon,\quad\max_{1\leq n\leq N}\|e_{\phi}^{n-1/2}\|_{\infty}\leq1-\epsilon,
		\end{aligned}
	\end{equation}
and furthermore, \eqref{auxiliary-bounds:e1} together with $U_\alpha^{n}=U^{n}$, $\Phi_\alpha^{n+1/2}=\Phi^{n+1/2}$ implies the conclusion \eqref{Numerical-solution-bounded}.
The proof is completed.
\end{proof}

\begin{remark}
    Since $e_{\psi}^0=0$, combining \eqref{conclu:epsi1-L2}, \eqref{eq:diff-etapsi} with Theorems \ref{thm:L2-convergence} and \ref{thm:Equivalence and uniform boundedness}, we have
    $$
        \| e_\psi^{n} - e_\psi^{n-1} \| \leq C \tau_n (\tau^2 + h^4), \quad 1 \leq n \leq N.
    $$
 Furthermore, it follows from \eqref{eq:diff-etaphi} that
    \begin{equation}\label{eq:diff-e-phi}
         \| e_\phi^{n+1/2} - e_\phi^{n-1/2} \|_1 \leq C \tau_{n+1} (\tau^2 + h^4), \quad 2 \leq n \leq N-1.
    \end{equation}
\end{remark}

Next, we will establish the unconditional optimal-order $H^1$-norm error estimate for the LRCD scheme.
\begin{theorem}[$H^1$-norm error estimate for the LRCD scheme]\label{thm:H1-convergence}
Under the conditions of Theorems \ref{thm:L2-convergence}--\ref{thm:Equivalence and uniform boundedness}, there exists a positive constant $C_{\star}$, depending on $C_{\Omega}$, $ C_0$, $ C_*$, $\lambda$, $\kappa$, $\mal{K}$, $T$, and the norms of the exact solutions, such that 
	\begin{equation*} 
		\max_{1\leq n\leq N}\left(\|U^{n}-u^{n}\|_1+\|\Phi^{n-1/2}-\phi^{n-1/2}\|_1+\|\Psi^{n}-\psi^{n}\|_1\right)\leq C_{\star}(\tau^2+h^4).
	\end{equation*}
\end{theorem}
\begin{proof}
The error estimate in \eqref{conclu:original-error-L2} already gives $\|\Phi^{n-1/2}-\phi^{n-1/2}\|_{1}\leq C_{*}(\tau^{2}+h^{4})$. Thus, we only need to show the $H^1$-norm error estimate for $U^{n}-u^{n}$ and $\Psi^{n}-\psi^{n}$.
            
Applying $\mal{A}_h$ to both sides of \eqref{err:u}, taking the discrete inner product with $\delta_{t}e_u^{n+1}$ and keeping the real part, we obtain
	$$
        \begin{aligned}
            -(\Lambda_{h}e_{u}^{n+1},e_{u}^{n+1})+(\Lambda_{h}e_{u}^{n},e_{u}^{n}) 
			&= -2\lambda^{-1}\tau_{n+1} \Re \big( \mal{A}_h \Gamma_u^{n+1/2}+r_{u}^{n+1/2}, \delta_t e_u^{n+1} \big)\\
            &\leq C \tau_{n+1} \big( \| \Gamma_u^{n+1/2} \|^2 + \|r_{u}^{n+1/2}\|^2 + \| \delta_t e_u^{n+1} \|^2 \big).
        \end{aligned}
    $$
 Summing over $n$ from 0 to $m$ ($0\leq m\leq N-1$), and using Lemma \ref{lem:lambda-bound} together with $e_u^0=0$, yields
    $$
		\frac{2}{3}|e_{u}^{m+1}|_{1}^{2} \leq -(\Lambda_{h}e_{u}^{m+1}, e_{u}^{m+1})\leq C\sum_{n=0}^{m}\tau_{n+1}\big(\|\Gamma_{u}^{n+1/2}\|^{2}+\|r_{u}^{n+1/2}\|^2+\|\delta_{t}e_{u}^{n+1}\|^{2}\big). 
	$$
Notice that \eqref{Numerical-solution-bounded} and \eqref{conclu:original-error-L2} imply
	\begin{equation}\label{eq:Gamma_u}
		\|\Gamma_u^{n+1/2}\|  \leq\|\Phi^{n+1/2}\|_\infty\|\tilde{e}_u^{n+1/2}\|+\|e_\phi^{n+1/2}\|\|\widetilde{u}^{n+1/2}\|_\infty \leq C(\tau^2+h^4).
	\end{equation}
Hence, Lemma \ref{lem:poincare}, \eqref{Numerical-solution-bounded} and \eqref{conclu:original-error-L2} shows
    \begin{equation}\label{conclu:eu-H1}
        \|e_{u}^{m+1}\|_{1}\leq C_{\star} (\tau^2+h^{4}).
    \end{equation}
    
In light of $U^{n}=u^{n}+e_u^{n}$ and Theorem \ref{thm:invariant-conservation}, we have
	\begin{equation*}
		e_\psi^{n}=\Psi^{n}-\psi^{n}=|U^{n}|^2-|u^{n}|^2=2\Re(e_u^{n}\,\overline{u^{n}})+|e_u^{n}|^2.
	\end{equation*}
Combining this identity with \eqref{conclu:original-error-L2}, \eqref{conclu:eu-H1} and Lemmas \ref{lem:poincare}, we readily obtain
   \begin{equation}\label{conclu:epsi-H1}
	   \|e_\psi^{n}\|_1  \leq C |e_\psi^{n}|_1  \leq C\bigl (|e_u^{n}\overline{u^{n}}|_1 +| |e_u^{n}|^2|_1\bigr) 
          \leq C\|e_u^{n}\|_1+C\|e_u^{n}\|_\infty\|e_u^{n}\|_1 \leq C_{\star}(\tau^2+h^4).
	\end{equation}
The proof is completed following \eqref{conclu:eu-H1} and \eqref{conclu:epsi-H1}.
\end{proof}

\subsection{$L^\infty$-norm error estimate}
In this subsection, we shall derive the unconditional optimal-order $L^\infty$-norm error estimates for the variable-step LRCD scheme. The optimal-order $L^{\infty}$-norm error estimate for $ \Phi^{n-1/2}-\phi^{n-1/2} $ has already been presented in \eqref{conclu:original-error-L2}. Moreover, \eqref{conclu:uniform_eu:1} and \eqref{conclu:uniform_eu:2} provide a suboptimal error estimate for $\|U^{n}-u^{n}\|_\infty$. To derive an optimal-order error estimate, building upon the uniform boundedness results established in Theorem \ref{thm:Equivalence and uniform boundedness}, we proceed to derive an $H^2$ semi-norm estimate, which, together with the discrete embedding inequality (see Lemma \ref{lem:discrete-embedding}) and Theorem \ref{thm:L2-convergence}, then yields the desired $L^\infty$-norm error estimate.

\begin{theorem}[$L^\infty$-norm error estimate for the LRCD scheme]\label{thm:L-inf-convergence}
Under the conditions of Theorems \ref{thm:L2-convergence}--\ref{thm:Equivalence and uniform boundedness}, there exists a positive constant $C_{\sharp}$, depending on $ C_{\Omega}$, $C_0$, $C_{*}$, $\lambda$, $\kappa$, $\mal{K}$, $T$, and the norms of the exact solutions, such that
    $$
		\max_{1\leq n\leq N}\left(\|U^{n}-u^{n}\|_\infty+ \|\Phi^{n-1/2}-\phi^{n-1/2}\|_\infty +\|\Psi^{n}-\psi^{n}\|_\infty\right)\leq C_{\sharp}(\tau^2+h^4).
	$$
\end{theorem}
\begin{proof} We first show the error estimate for $\|U^{n}-u^{n}\|_\infty$. Notice that
    \begin{equation*}
        \begin{aligned}
            \| \widetilde{U}^{n+1/2} - \widetilde{U}^{n-1/2} \|
            & = \frac{1}{2} \| \tau_{n+1} \delta_t U^{n+1} + \tau_n \delta_t U^{n} \| \\
            & = \frac{1}{2} \| \tau_{n+1} ( \delta_t u^{n+1} + \delta_t e_u^{n+1} ) + \tau_n ( \delta_t u^{n} + \delta_t e_u^{n} ) \|   \leq C \tau_{n+1},\\
        \| \tilde{e}_u^{n+1/2} - \tilde{e}_u^{n-1/2} \| &= \frac{1}{2} \| \tau_{n+1} \delta_t e_u^{n+1} + \tau_n \delta_t e_u^{n} \| \leq C \tau_{n+1} (\tau^2 + h^4).   
        \end{aligned}
    \end{equation*}
Therefore, collecting the above estimates with  \eqref{conclu:original-error-L2}--\eqref{eq:diff-e-phi}, we obtain
    \begin{equation}\label{eq:diff-Gamma-norm}
        \begin{aligned}
            \| \Gamma_{u}^{n+1/2} - \Gamma_{u}^{n-1/2} \|
            & \leq  \big\| e_\phi^{n+1/2} - e_\phi^{n-1/2} \big\| \| \widetilde{U}^{n+1/2} \|_\infty + \| e_\phi^{n-1/2} \|_\infty \big\| \widetilde{U}^{n+1/2} - \widetilde{U}^{n-1/2} \big\| \\
            &\quad + \big\| \phi^{n+1/2} - \phi^{n-1/2} \big\|_\infty \| \tilde{e}_u^{n+1/2} \| + \| \phi^{n-1/2} \|_\infty \big\| \tilde{e}_u^{n+1/2} - \tilde{e}_u^{n-1/2} \big\|  \\
            &\leq  C \tau_{n+1} (\tau^2 + h^4), \qquad 2 \leq n \leq N-1.
        \end{aligned}
    \end{equation}
    Next, taking the discrete inner product of the error equation \eqref{err:u} with $\Lambda_h \delta_t e_u^{n+1}$ and then taking the real part, we obtain
    $$
        \Re \big( \mrm{i} \delta_t e_u^{n+1}, \Lambda_h \delta_t e_u^{n+1} \big) + \lambda\Re \big( \mal{A}_h^{-1} \Lambda_h \tilde{e}_u^{n+1/2}, \Lambda_h \delta_t e_u^{n+1} \big) = \Re \big( \Gamma_u^{n+1/2} + \mal{A}_h^{-1} r_u^{n+1/2}, \Lambda_h \delta_t e_u^{n+1} \big),
    $$
    which, by Lemma \ref{lem:compact-selfadjoint-real}, implies
    \begin{equation}\label{eq:diff-u-H2}
        \frac{1}{2} \big[ \big( \mal{A}_h^{-1} \Lambda_h e_u^{n+1}, \Lambda_h e_u^{n+1} \big) - \big( \mal{A}_h^{-1} \Lambda_h e_u^{n}, \Lambda_h e_u^{n} \big) \big] = \lambda^{-1}\Re \big( \Gamma_u^{n+1/2}+ \mal{A}_h^{-1} r_u^{n+1/2}, \Lambda_h e_u^{n+1} - \Lambda_h e_u^{n} \big).
    \end{equation}
In particular, for $n=0$, \eqref{eq:diff-u-H2} reduces to  the estimate
    $$
        \begin{aligned}
            \frac{1}{2} \big( \mal{A}_h^{-1} \Lambda_h e_u^1, \Lambda_h e_u^1 \big)
            & = \lambda^{-1}\Re \big( \Gamma_u^{1/2}+ \mal{A}_h^{-1} r_u^{1/2}, \Lambda_h e_u^1 \big) \leq \lambda^{-1}\big(\| \Gamma_u^{1/2} \| + \frac{9}{4}\|r_u^{1/2} \| \big) \| \Lambda_h e_u^1 \| \\
            & \leq \frac{1}{4} \big( \mal{A}_h^{-1} \Lambda_h e_u^1, \Lambda_h e_u^1 \big) + C (\tau^2 + h^4)^2.
        \end{aligned}
    $$
where we have used $ e_u^0=0$, \eqref{eq:Gamma_u}, and Lemma \ref{lem:H2}. Consequently,
    \begin{equation}\label{eq:u1-H2}
        \|\Lambda_h e_u^1\|^2 \le  \big( \mal{A}_h^{-1} \Lambda_h e_u^1, \Lambda_h e_u^1 \big) \leq C (\tau^2 + h^4)^2.
    \end{equation}

Now, summing \eqref{eq:diff-u-H2} from $n=1$ to $m$ ($1 \leq m \leq N-1$) and applying Lemma \ref{lem:summation_by_parts}, we obtain
    \begin{equation}\label{eq:um-H2}
        \begin{aligned}
            & \quad \frac{1}{2} \big[ \big( \mal{A}_h^{-1} \Lambda_h e_u^{m+1}, \Lambda_h e_u^{m+1} \big) - \big( \mal{A}_h^{-1} \Lambda_h e_u^1, \Lambda_h e_u^1 \big) \big] \\
            & \leq \lambda^{-1}\Big(\big| \big( \Gamma_u^{m+1/2} + \mal{A}_h^{-1} r_u^{m+1/2}, \Lambda_h e_u^{m+1} \big) \big| + \big| \big( \Gamma_u^{3/2} + \mal{A}_h^{-1} r_u^{3/2}, \Lambda_h e_u^1 \big) \big|\\
            & \quad +\sum_{n=2}^m \big| \big( \Gamma_u^{n+1/2} - \Gamma_u^{n-1/2} + \mal{A}_h^{-1}( r_u^{n+1/2} - r_u^{n-1/2}), \Lambda_h e_u^{n} \big)\big|\Big)= \sum_{j=1}^3 \mal{J}_{j},
        \end{aligned}
    \end{equation}
in which, by \eqref{eq:Gamma_u}, \eqref{eq:u1-H2}, Lemmas \ref{lem:H2} and \ref{lem:truncation-errors}, and Young’s inequality, we have
    $$
        \begin{aligned}
            \mal{J}_{1}
            &\leq \frac{1}{4}\|\Lambda_h e_u^{m+1}\|^2 +C(\|\Gamma_u^{m+1/2}\|^2 + \|r_u^{m+1/2}\|^2)
            \leq \frac{1}{4} \big( \mal{A}_h^{-1} \Lambda_h e_u^{m+1}, \Lambda_h e_u^{m+1} \big) + C (\tau^2 + h^4)^2,\\
            \mal{J}_{2}
            & \leq C ( \|\Lambda_h e_u^1\|^2 + \|\Gamma_u^{3/2}\|^2 + \| r_u^{3/2}\|^2)
            \leq C (\tau^2 + h^4)^2.
        \end{aligned}
    $$
For $2 \leq n \leq m$, it follows from \eqref{eq:diff-Gamma-norm} and Lemmas \ref{lem:H2}, \ref{lem:truncation-errors} that
\begin{equation*}
    \begin{aligned}
        \mal{J}_{3}
        & \leq \sum_{n=2}^m \big( \|\Gamma_u^{n+1/2} - \Gamma_u^{n-1/2}\|+ \frac{9}{4}\|r_u^{n+1/2} - r_u^{n-1/2}\| \big) \|\Lambda_h e_u^{n}\| \\ 
        & \leq C \sum_{n=2}^m \tau_{n+1} (\tau^2 + h^4) \| \Lambda_h e_u^{n} \|\\
        & \leq C \sum_{n=2}^m \tau_{n+1} \big[ (\tau^2 + h^4)^2 + \big( \mal{A}_h^{-1} \Lambda_h e_u^{n}, \Lambda_h e_u^{n} \big) \big].
    \end{aligned}
\end{equation*}
Therefore, substituting the estimates $\mal{J}_{1}$ -- $\mal{J}_{3}$ along with \eqref{eq:u1-H2} into \eqref{eq:um-H2}, 
an application of the discrete Gronwall inequality, together with  Lemma \ref{lem:H2}, yields
    $$
        \|\Lambda_he_u^{n}\| \le \big( \mal{A}_h^{-1} \Lambda_h e_u^{n}, \Lambda_h e_u^{n} \big)^{\frac{1}{2}} \leq C (\tau^2+h^4).
    $$
This combined with \eqref{conclu:original-error-L2} and Lemma \ref{lem:discrete-embedding} further leads to
    \begin{equation}\label{conclu:e-u-Linf}
         \| e_u^{n} \|_\infty \leq C_{\sharp} (\tau^2 + h^4), \quad 1 \leq n \leq N.
    \end{equation}
    
Next, it follows from Theorem \ref{thm:invariant-conservation} that $ e_\psi^{n} = \Psi^{n} - \psi^{n} = |U^{n}|^2 - |u^{n}|^2$. Therefore, together with \eqref{Numerical-solution-bounded} and \eqref{conclu:e-u-Linf}, we have
  \begin{equation}\label{conclu:e-psi-Linf}
        \| e_{\psi}^{n} \|_\infty \leq \big( \| U^{n} \|_\infty + \| u^{n} \|_\infty \big) \| e_u^{n} \|_\infty  \leq C_{\sharp} (\tau^2 + h^4), \quad 1 \leq n \leq N.
  \end{equation}
Thus, the conclusion follows immediately from \eqref{conclu:original-error-L2}, \eqref{conclu:e-u-Linf} and \eqref{conclu:e-psi-Linf}.
\end{proof}

\section{Numerical experiments}\label{sec:numer_exper}
In this section, we present several numerical examples to verify the theoretical results and to illustrate the performance of the proposed variable-step LRCD scheme. All computations are performed using MATLAB R2025b on an HP Laptop with the configuration: Intel(R) Core(TM) i5-1135G7 CPU @ 2.40 GHz and 16.0 GB RAM.

\begin{example}[Convergence test]\label{exm:e1}
In this example, we verify the accuracy of the proposed variable-step LRCD scheme for the following forced Schr\"{o}dinger--Poisson system:
	$$
        \left\{
            \begin{aligned}
                & \mrm{i}u_t + \lambda \Delta u = \phi u + f_s(x,y,t), \\
                & \Delta \phi = |u|^2 + f_p(x,y,t),
            \end{aligned}
        \right.
    $$
on the computational domain $(-1,1)^2 \times [0,1]$ with $\lambda= \frac{1}{2}$. The source terms $f_s$ and $f_p$ are given such that the manufactured exact solutions are  
	\begin{equation*}
			 u(x,y,t)=(1+i)\sin(\pi x)\sin(\pi y)e^{-t}, \quad
			 \phi(x,y,t)=\sin(\pi x)\sin(\pi y)e^{-t}.
	\end{equation*}
\end{example}

\begin{figure}[!htbp]
		\centering
		\includegraphics[scale=0.8]{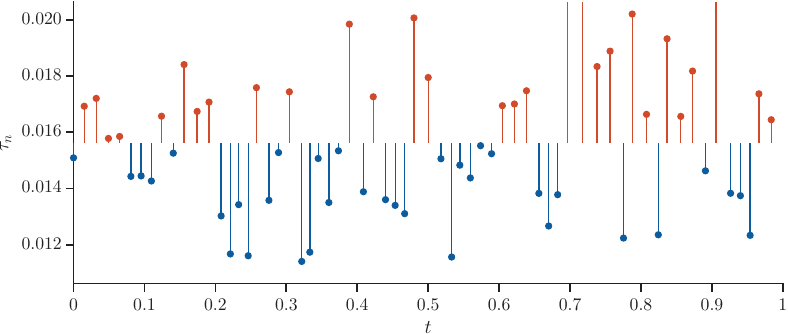}
		\caption{Distribution of randomly perturbed time steps for $N=64$.}
    \label{fig:random-time-steps}
\end{figure}

For the temporal convergence test, we fix the uniform spatial grid with $M=200$ and choose the number of time steps as $N=32,\ 64,\ 128,\ 256$, respectively. For the spatial convergence test, we set $M=8,\ 16,\ 32,\ 64$ with $N=2000$. Unless otherwise specified, the nonuniform temporal grids used in this paper are generated by introducing random perturbations of up to $30\%$ around the corresponding uniform reference time steps $\bar{\tau}=T/N$. As an illustration, Fig.~\ref{fig:random-time-steps} shows the nonuniform temporal grids for $N=64$, for which the time steps fluctuate approximately within the interval $[0.011, 0.020]$.
    
The errors and corresponding convergence orders in the discrete $L^2$-, $L^\infty$- and $H^1$-norms for $u$ and $\phi$ are reported in Tables~\ref{tab:nonuniform-temporal-u}--\ref{tab:nonuniform-spatial-phi}. As can be observed, these results clearly demonstrate that the proposed variable-step LRCD scheme achieves second-order accuracy in time and fourth-order accuracy in space, which are in excellent agreement with the theoretical results established in Theorems \ref{thm:L2-convergence}, \ref{thm:H1-convergence} and \ref{thm:L-inf-convergence}.
    \begin{table}[!htbp] 
	\centering
    \setlength{\abovecaptionskip}{0.0cm} 
	\setlength{\belowcaptionskip}{0.0cm}    
	\caption{Errors and temporal convergence orders of $u$ at $t=T$ with $M=200$.}\label{tab:nonuniform-temporal-u}
	\begin{tabular}{ccccccc}
		\toprule
		$N$ & $L^2$ error  & Order & $L^{\infty}$ error  & Order & $H^1$ error   & Order \\
			\midrule
		$32$     & $2.2539\times 10^{-4}$ & ---   & $2.5268\times 10^{-4}$ & ---   & $1.0300\times 10^{-3}$ & ---   \\
		$64$     & $6.6039\times 10^{-5}$ & 1.77  & $7.3709\times 10^{-5}$ & 1.78  & $3.0165\times 10^{-4}$ & 1.77  \\
		$128$     & $1.6703\times 10^{-5}$ & 1.98  & $1.8649\times 10^{-5}$ & 1.98  & $7.6298\times 10^{-5}$ & 1.98  \\
		$256$     & $4.1273\times 10^{-6}$ & 2.02  & $4.6202\times 10^{-6}$ & 2.01  & $1.8858\times 10^{-5}$ & 2.01  \\
			\bottomrule
		\end{tabular}
        \vspace{-8pt}
	\end{table}
\begin{table}[!htbp] 
	\centering
        \setlength{\abovecaptionskip}{0.0cm} 
	\setlength{\belowcaptionskip}{0.0cm}
	\caption{Errors and temporal convergence orders of $\phi$ at $t=t_{N-1/2}$ with  $M=200$.}
		\label{tab:nonuniform-temporal-phi}
		\begin{tabular}{ccccccc}
			\toprule
			$N$ & $L^2$ error            & Order & $L^{\infty}$ error     & Order & $H^1$ error            & Order \\
			\midrule
			$32$      & $5.8126\times 10^{-5}$ & ---   & $4.5586\times 10^{-5}$ & ---   & $1.5308\times 10^{-4}$ & ---   \\
			$64$      & $1.6778\times 10^{-5}$ & 1.79  & $1.3147\times 10^{-5}$ & 1.79  & $4.4205\times 10^{-5}$ & 1.79  \\
			$128$     & $4.2315\times 10^{-6}$ & 1.99  & $3.3128\times 10^{-6}$ & 1.99  & $1.1150\times 10^{-5}$ & 1.99  \\
			$256$     & $9.9288\times 10^{-7}$ & 2.09  & $7.7739\times 10^{-7}$ & 2.09  & $2.6162\times 10^{-6}$ & 2.09  \\
			\bottomrule
		\end{tabular}
                \vspace{-8pt}
	\end{table}
	\begin{table}[!htbp]
		\centering
            \setlength{\abovecaptionskip}{0.0cm} 
	\setlength{\belowcaptionskip}{0.0cm}
		\caption{Errors and spatial convergence orders of $u$ at $t=T$ with $N=2000$.}
		\label{tab:nonuniform-spatial-u}
		\begin{tabular}{ccccccc}
			\toprule
			$M$  & $L^2$ error            & Order & $L^{\infty}$ error     & Order & $H^1$ error            & Order \\
			\midrule
			$8$  & $3.2415\times 10^{-3}$ & ---   & $3.8061\times 10^{-3}$ & ---   & $1.4110\times 10^{-2}$ & ---   \\
			$16$ & $1.9850\times 10^{-4}$ & 4.03  & $2.3200\times 10^{-4}$ & 4.04  & $8.8016\times 10^{-4}$ & 4.00  \\
			$32$ & $1.2288\times 10^{-5}$ & 4.01  & $1.4360\times 10^{-5}$ & 4.01  & $5.4727\times 10^{-5}$ & 4.01  \\
			$64$ & $7.0727\times 10^{-7}$ & 4.11  & $8.2798\times 10^{-7}$ & 4.11  & $3.1421\times 10^{-6}$ & 4.12  \\
			\bottomrule
		\end{tabular}
                \vspace{-8pt}
	\end{table}
	\begin{table}[!htbp] 
		\centering
            \setlength{\abovecaptionskip}{0.0cm} 
	\setlength{\belowcaptionskip}{0.0cm}
		\caption{Errors and spatial convergence orders of $\phi$ at $t=t_{N-1/2}$ with  $N=2000$.}
		\label{tab:nonuniform-spatial-phi}
		\begin{tabular}{ccccccc}
			\toprule
			$M$  & $L^2$ error            & Order & $L^{\infty}$ error     & Order & $H^1$ error            & Order \\
			\midrule
			$8$  & $6.9179\times 10^{-4}$ & ---   & $8.3430\times 10^{-4}$ & ---   & $2.8884\times 10^{-3}$ & ---   \\
			$16$ & $4.2281\times 10^{-5}$ & 4.03  & $5.0880\times 10^{-5}$ & 4.03  & $1.7994\times 10^{-4}$ & 4.00  \\
			$32$ & $2.6234\times 10^{-6}$ & 4.01  & $3.1535\times 10^{-6}$ & 4.01  & $1.1232\times 10^{-5}$ & 4.00  \\
			$64$ & $1.5791\times 10^{-7}$ & 4.05  & $1.8627\times 10^{-7}$ & 4.08  & $6.9179\times 10^{-7}$ & 4.02  \\
			\bottomrule
		\end{tabular}
                \vspace{-8pt}
	\end{table}

\begin{example}[Structure-preserving test]\label{exm:e2}
In this example, we examine the discrete mass conservation and density compatibility for model \eqref{model:sp} with $\lambda=\frac{1}{50}$ on the spatial domain $\Omega=(-1,1)^2$. The initial condition is chosen as 
$$
    u_0(x,y)=\Big[\sin\big(\frac{x}{\pi}\big)
    +\mrm{i}\cos\big(\frac{y}{\pi}\big)\Big](1-x^2)(1-y^2).
$$
\end{example}

\begin{figure}[!htbp]
		\centering
		\includegraphics[scale=0.8]{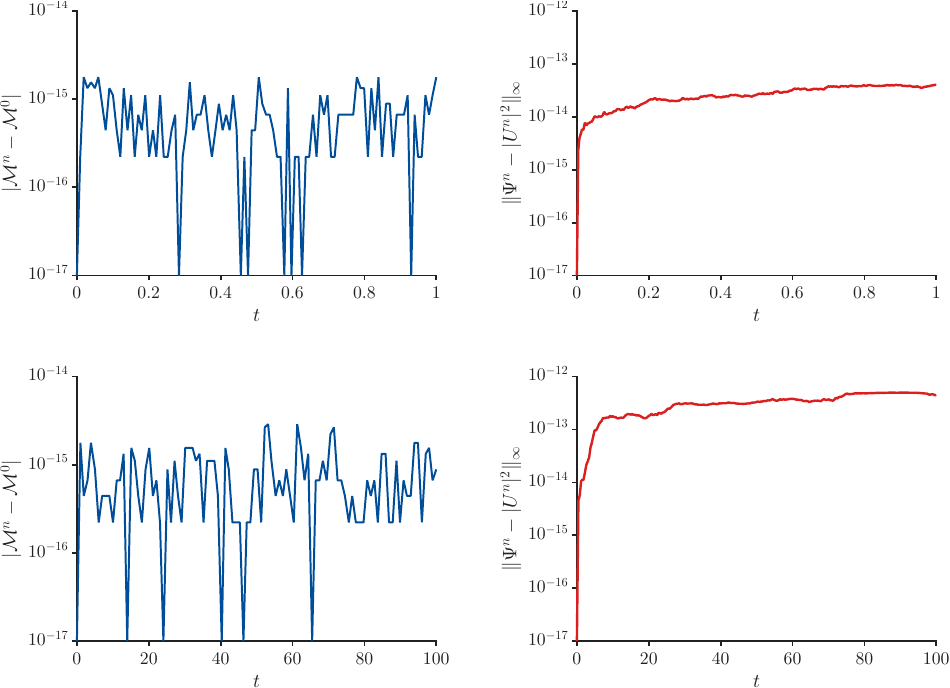}
            \setlength{\abovecaptionskip}{0.0cm} 
	\setlength{\belowcaptionskip}{0.0cm}
		\caption{Discrete mass errors and density compatibility errors for $T=1$ (top) and $T=100$ (bottom).}
		\label{fig:conservation}
\end{figure}

We perform simulations for two different scale final times, $T=1$ and $T=100$. In both cases, each spatial direction is partitioned into $M=80$ uniform intervals, and the time interval $[0, T]$ is divided into $N=1000$ steps using random perturbations of up to $30\%$. Fig.~\ref{fig:conservation} displays the evolution of the discrete mass error $|\mal{M}^{n}-\mal{M}^{0}|$ and the maximum density compatibility error $\Psi^{n}-|U^{n}|^2$ for $T=1$ and $T=100$, respectively. It is seen that throughout the simulations, both errors remain at the level of machine precision, confirming the discrete conservation laws established in Theorems \ref{thm:mass-conservation} and \ref{thm:invariant-conservation} for the proposed variable-step LRCD scheme. This also demonstrates the excellent stability and conservation properties of the proposed scheme, even when larger time steps are used for the long-term simulation with $T=100$.

To improve computational efficiency of the proposed variable-step LRCD scheme, we employ a solution-variation-based adaptive time-stepping strategy. Motivated by the adaptive strategies in \cite{LJZ2022}, we monitor the relative errors of both the wave function $U$ and the auxiliary density variable $\Psi$. Specifically, we define
\begin{equation}\label{adp:indicator} 
    \eta_U^{n} = \frac{\|U^{n}-U^{n-1}\|}{\|U^{n}\|},\quad \eta_\Psi^{n} = \frac{ \| \Psi^{n} - \Psi^{n-1} \| }{ \| \Psi^{n} \| }, \quad \eta^{n} = \max \left\{ \eta_U^{n}, \eta_\Psi^{n} \right\}.
\end{equation}
Then, given the time step $\tau_n$, the candidate adaptive time step is predicted by
\begin{equation}\label{adp:tau-ada}
    \tau_{\mathrm{ada}} = \alpha \tau_n \bigg( \frac{\mathrm{Tol}}{ \max\{ \eta^{n}, \varepsilon \} } \bigg)^{1/2},
\end{equation}
where $\mathrm{Tol}>0$ is the prescribed tolerance, $\alpha\in(0,1)$ is a safety factor, and $\varepsilon>0$ is a small number used to avoid division by zero. 
The complete adaptive procedure is summarized in Algorithm~\ref{alg:adaptive}.
\begin{algorithm}[t]
\caption{Solution-variation-based adaptive time-stepping strategy}\label{alg:adaptive}
\begin{algorithmic}[1]
\Require Given $U^{n-1}$, $\Psi^{n-1}$, $\alpha$, $\mathrm{Tol}$, 
$\tau_{\min}$, $\tau_{\max}$, $\gamma_{\max}$, $\varepsilon$, 
and $\tau_n$.

\State Compute $\{U^n, \Psi^n\}$ by the proposed variable-step LRCD scheme with the given time step $\tau_n$.

\State Calculate the relative error indicator $\eta^n$ by \eqref{adp:indicator}.

\State Calculate the candidate adaptive time step $\tau_{\mathrm{ada}}$ by \eqref{adp:tau-ada}.

\If{$\eta^n\leq\mathrm{Tol}$ or $\tau_n=\tau_{\min}$}
    \State Set
    $\tau_{n+1}
    =\min\{\max\{\tau_{\min},\tau_{\mathrm{ada}}\},
    \tau_{\max},\gamma_{\max}\tau_n\}$.
\Else
  \State Go to Step 1 and recalculate with the new time step
  $\tau_n=\max\{\tau_{\min},\tau_{\mathrm{ada}}\}$.
\EndIf
\end{algorithmic}
\end{algorithm}

\begin{example}[Adaptive performance for a collision-type manufactured solution]\label{exm:e3}
To assess the performance of the adaptive time-stepping strategy, we consider the forced Schr\"{o}dinger--Poisson problem in Example \ref{exm:e1} with $f_p=0$, $\lambda=\frac{1}{2}$, and the computational domain
$(-10,10)^2\times [0,4]$.  The collision-type wave function is prescribed as
\[ 
u(x,y,t)= e^{- [x-d(t))]^2 -y^2 + \frac{\mrm{i}x}{2}} 
   +e^{- [x+d(t)]^2 -y^2 -\frac{\mrm{i}x}{2}},\quad
d(t)=3\tanh\bigl(12(t-2)\bigr).
\] 
\end{example}

\begin{figure}[!htb]
    \centering
    \includegraphics[scale=0.8]{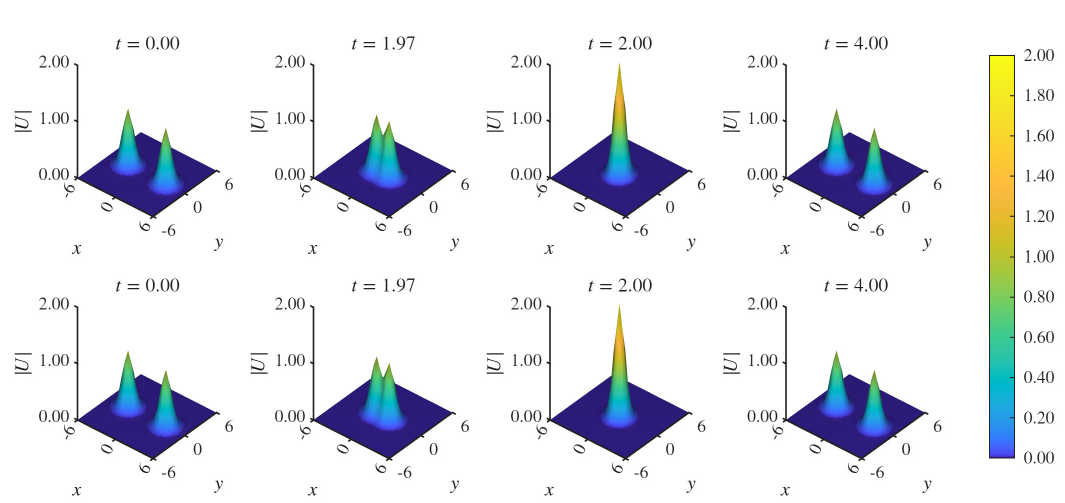}
    \setlength{\abovecaptionskip}{0.0cm}
    \setlength{\belowcaptionskip}{0.0cm}
    \caption{Snapshots of $|U|$ at $t=0,1.97,2,4$: fine uniform (top) and adaptive (bottom) time-stepping.}
    \label{fig:sp-tanh-snapshots}
\end{figure}

\begin{figure}[!htb]
    \centering
    \includegraphics[scale=0.7]{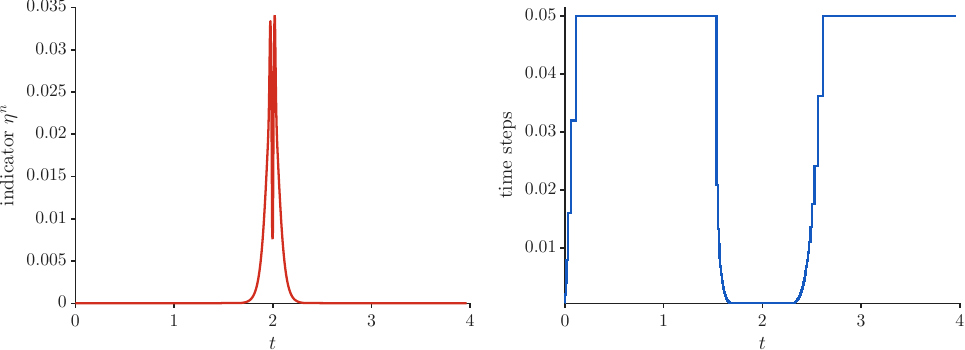}
    \setlength{\abovecaptionskip}{0.0cm}
    \setlength{\belowcaptionskip}{0.0cm}
    \caption{Evolution of the relative error indicator $\eta^n$ (left) and the adaptive time steps (right).}
    \label{fig:sp-tanh-indicator}
\end{figure}

In the simulation, we use $M=40$ spatial subintervals in each direction and set
$
\tau_{\min}=5\times 10^{-4}, \tau_{\max}=5\times 10^{-2}, \mathrm{Tol}=10^{-4},
$
together with
$
\alpha=0.9, \gamma_{\max}=2, \varepsilon=10^{-14}.
$
Fig.~\ref{fig:sp-tanh-snapshots} presents the numerical solutions obtained with the uniform fine time step $\tau_{\min}$ and with the proposed adaptive strategy described in Algorithm~\ref{alg:adaptive}. As can be seen, the two Gaussian packets are initially well separated. As $t$ increases, they move toward the center and overlap significantly at $t=2$, forming a concentrated central profile. Subsequently, they complete their collision and pass through one another, being completely separated at $t=4$. Throughout the simulation, the results obtained with the adaptive strategy are visually indistinguishable from those obtained with a fine uniform time step. Moreover, as shown in Fig.~\ref{fig:sp-tanh-indicator}, relatively large time steps are used during most of the simulation, whereas the time step decreases significantly around $t=2$, where both the solution and the relative error indicator $\eta^n$ vary rapidly. Therefore, Algorithm~\ref{alg:adaptive} can effectively adjust the time step according to this local temporal dynamics, thereby confirming the reliability of the adaptive time-stepping strategy for the proposed variable-step LRCD scheme. 

\begin{figure}[!htb]
    \centering
    \includegraphics[scale=0.7]{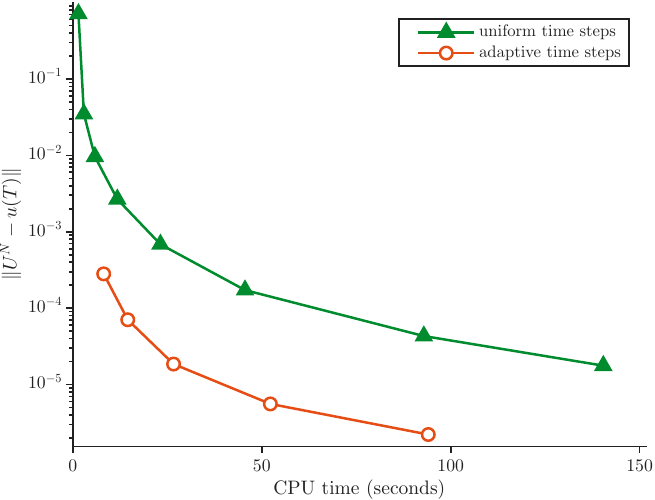}
    \setlength{\abovecaptionskip}{0.0cm}
    \setlength{\belowcaptionskip}{0.0cm}
    \caption{Computational efficiency: fine uniform versus adaptive time-stepping.}
    \label{fig:sp-tanh-error-cpu}
\end{figure}

To further evaluate the computational efficiency, we compare the discrete $L^2$-norm errors of $U$ at the final time $T$ and the corresponding CPU times obtained using the uniform and adaptive time-stepping strategies. The uniform time steps are chosen as $ \tau=5\times10^{-2},\ 2.5\times10^{-2},\ 1.25\times10^{-2},\ 6.25\times10^{-3},\ 3.125\times10^{-3},\ 1.5625\times10^{-3},\ 7.8125\times10^{-4}$, $5\times10^{-4}$, whereas the adaptive computations are performed with $(\tau_{\min},\tau_{\max})=(2\times 10^{-3}, 2\times 10^{-1}),\ (10^{-3},10^{-1}),\ (5\times 10^{-4},5\times 10^{-2}),\ (2.5\times 10^{-4},2.5\times 10^{-2})$, $(1.25\times10^{-4}, 1.25\times 10^{-2})$. The $L^2$-norm errors and CPU times for the various cases are presented in Fig.~\ref{fig:sp-tanh-error-cpu}. These results indicate that, at comparable error levels, the proposed adaptive strategy requires less CPU time than uniform time-stepping; conversely, at comparable computational cost, the adaptive strategy yields a smaller error. Consequently, the adaptive strategy achieves a more favorable balance between accuracy and computational efficiency.
For a more direct comparison, three representative computations are summarized in Table~\ref{tab:sp-tanh-efficiency}. The adaptive time-stepping scheme based on Algorithm~\ref{alg:adaptive}, with $(\tau_{\min},\tau_{\max})=(5\times 10^{-4}, 5\times 10^{-2})$, achieves a terminal $L^2$-norm error nearly identical to the fine uniform time-stepping scheme with $\tau=5\times10^{-4}$, while reducing both the CPU time and the total number of time steps by more than $80\%$.
\begin{table}[!ht]
   \centering
   \setlength{\abovecaptionskip}{0.0cm} 
	\setlength{\belowcaptionskip}{0.0cm}
   \caption{Computational efficiency: coarse uniform, fine uniform, and adaptive time-stepping.}\label{tab:sp-tanh-efficiency}
    \begin{tabular}{cccccc}
     \hline
Method & Time step & Average time step & $\|U^{N}-u(T)\|$ & CPU (s) &\# Steps \\
\hline
Uniform & $5.0\times10^{-2}$ & $5.0\times10^{-2}$ & $7.1371\times10^{-1}$
& 1.487 & 80 \\
Adaptive & $(5.0\times10^{-4},\,5.0\times 10^{-2})$ & $2.6025\times10^{-3}$
& $1.8549\times10^{-5}$ & 26.657 & 1537 \\
Uniform & $5.0\times10^{-4}$ & $5.0\times10^{-4}$ & $1.7679\times10^{-5}$
& 140.386 & 8000 \\
    \hline
    \end{tabular}
\end{table}

\begin{example}[Dynamics under external potentials]\label{exm:e4}
To investigate the capability of the proposed variable-step LRCD scheme in resolving anisotropic wave dynamics, we consider the following Schr\"{o}dinger--Poisson system with a real-valued external potential $V$:
    $$
       \begin{cases}
         \mrm{i}u_t+\lambda\Delta u = \bigl(\phi+V(x,y)\bigr) u, 
               &\qquad \text{in } \Omega \times (0, T], \\
         \Delta\phi=|u|^2, &\qquad \text{in } \Omega \times (0, T],
       \end{cases}
    $$
supplemented with homogeneous Dirichlet boundary conditions
	$$
	   u=0,\quad\phi=0, \qquad \text{on }  \partial\Omega \times [0,T].
	$$
In the simulation, we take the computational domain $\Omega=(-8,8)^2$, the number of spatial grids $M=50$, the final time $T=10$, and $\lambda=\frac{1}{2}$, together with the vortex-type initial condition
    $$
	   u_0(x,y)=\frac{1}{\sqrt{2\pi}}e^{-(x^2+y^2)/4}(x+ \mrm{i}y).
	$$
We consider the similar pair of saddle-type external potentials, whose principal anisotropic directions are mutually perpendicular:
    $$
	   V_1(x,y)=\frac{1}{2}(x^2-y^2),\quad V_2(x,y)=\frac{1}{2}(-x^2+y^2),
	$$ 
where $V_1$ confines the motion along the $x$-direction and repels it along the $y$-direction, whereas $V_2$ acts in the reverse manner.
\end{example}

\begin{figure}[!htb]
    \centering
    \includegraphics[scale=0.8]{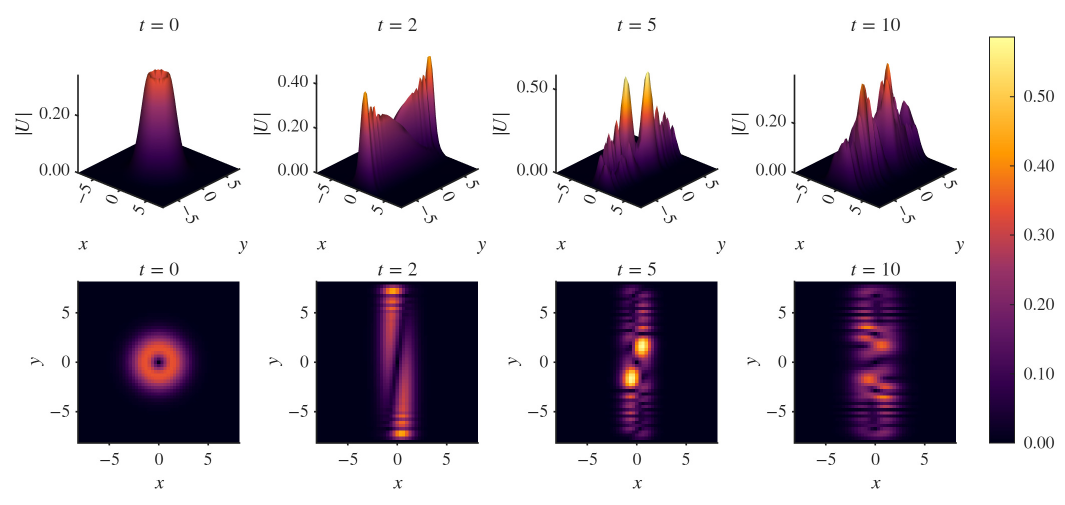}
    \setlength{\abovecaptionskip}{0.0cm}
    \setlength{\belowcaptionskip}{0.0cm}
    \caption{Snapshots of $|U|$ at $t=0,2,5,10$ for $V_1(x,y)=\frac{1}{2}(x^2-y^2)$: 3D views (top) and top views (bottom).}
    \label{fig:simulation1-V1-snapshots}
\end{figure}

\begin{figure}[!tbp]
    \centering
    \includegraphics[scale=0.8]{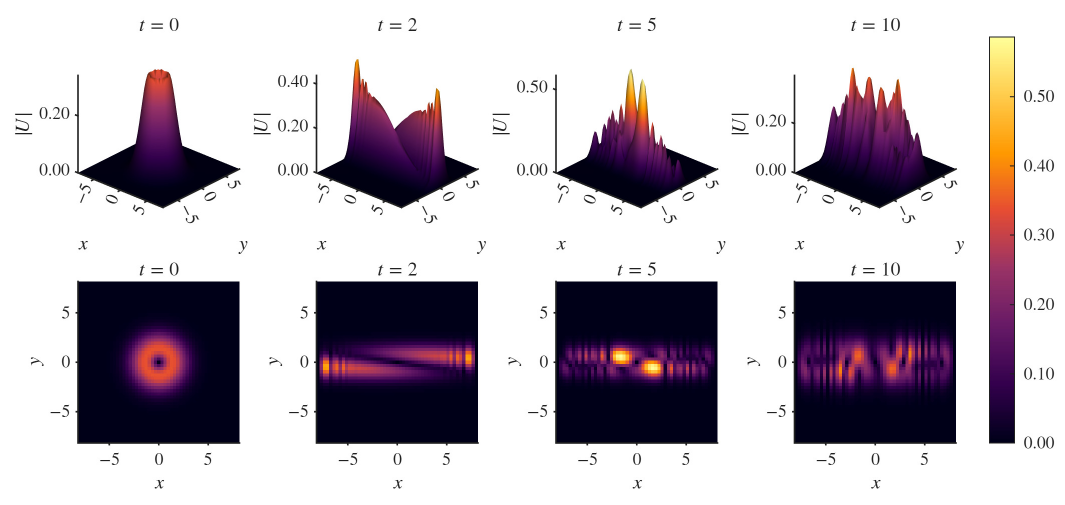}
    \setlength{\abovecaptionskip}{0.0cm}
    \setlength{\belowcaptionskip}{0.0cm}
    \caption{Snapshots of $|U|$ at $t=0,2,5,10$ for $V_2(x,y)=\frac{1}{2}(-x^2+y^2)$: 3D views (top) and top views (bottom).}
    \label{fig:simulation1-V2-snapshots}
\end{figure}

Figs.~\ref{fig:simulation1-V1-snapshots}--\ref{fig:simulation1-V2-snapshots} illustrate the evolution of the numerical solution $|U|$ at $t=0,2,5,10$ under the two distinct external potentials $V_1$ and $V_2$, respectively. In each figure, the first row displays the three-dimensional (3D) profile, and the second row shows the corresponding top view. For $V_1$, the initially radially symmetric ring deforms rapidly and stretches predominantly along the $y$-direction. Moreover, as time evolves, multiple oscillatory peaks emerge, while the solution remains mainly distributed along the vertical direction. For $V_2$, the behavior is analogous but oriented in the perpendicular direction. These observations are consistent with the simulation results reported in \cite{LYY2026}. 

\begin{figure}[!htb]
	\centering
	\includegraphics[scale=0.65]{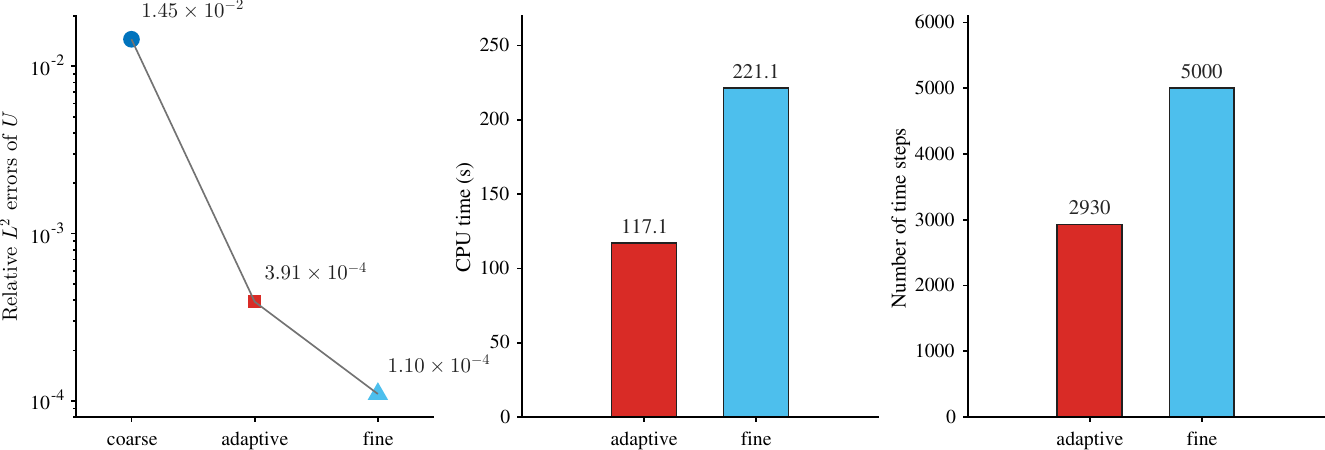}
	\setlength{\abovecaptionskip}{0.0cm} 
	\setlength{\belowcaptionskip}{0.0cm}
    \caption{Comparison of the uniform and adaptive time-stepping strategies for $V_1=\frac{1}{2}(x^2-y^2)$: relative $L^2$ errors of $U$ at $T=10$ (left), CPU times (middle), and total numbers of time steps (right).}
	\label{fig:simulation1-V1-adaptive}
\end{figure}

\begin{figure}[!htbp]
    \centering
    \includegraphics[scale=0.8]{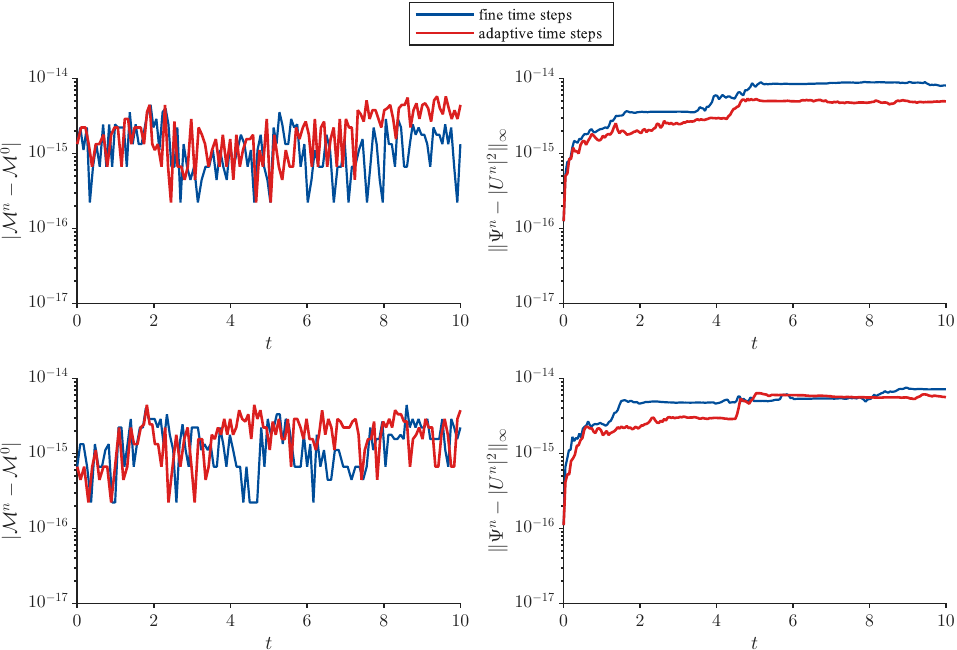}
    \setlength{\abovecaptionskip}{0.0cm}
    \setlength{\belowcaptionskip}{0.0cm}
    \caption{Discrete mass errors and density compatibility errors up to $T=10$ : $V_1$ (top) and $V_2$ (bottom).}
    \label{fig:simulation1-conservation}
\end{figure}

Next, we further evaluate the performance of the adaptive time-stepping strategy described in Algorithm~\ref{alg:adaptive}. Since the solutions corresponding to $V_1$ and $V_2$ exhibit nearly identical amplitudes, with their principal deformation directions being essentially reversed (see Figs.~\ref{fig:simulation1-V1-snapshots}--\ref{fig:simulation1-V2-snapshots}). 
Consequently, we present only the adaptive results for $V_1$ below, analogous observations hold for $V_2$. 
In the adaptive computation, we set $\mathrm{Tol}=8\times 10^{-3}$, $\alpha=0.9$, $\gamma_{\max}=2$, $\tau_{\min}=2\times 10^{-3}$, and $\tau_{\max}=2\times 10^{-2}$. For comparison, the coarse and fine uniform time steps are chosen as $\tau=2\times 10^{-2}$ and $\tau=2\times 10^{-3}$, respectively. Fig.~\ref{fig:simulation1-V1-adaptive} compares the relative $L^2$-norm errors of $U$ at $T=10$, defined as $e_U(T)={\|U(T)-U_{\rm ref}(T)\|}/{\|U_{\rm ref}(T)\|}$, where $U_{\rm ref}$ denotes the reference solution obtained with the finer uniform time step $\tau=10^{-3}$, together with the CPU times and total numbers of time steps. As observed, the adaptive time-stepping strategy yields an error of the same order as that obtained with the fine uniform time step, while reducing the CPU time by about $47\%$ and the total number of time steps from $5000$ to $2930$, thereby improving computational efficiency by nearly a factor of two.
Moreover, Fig.~\ref{fig:simulation1-conservation} show that both the discrete mass error and the maximum-norm density compatibility error remain at the level of machine precision throughout the adaptive simulations, confirming that the discrete conservation laws established in Theorems~\ref{thm:mass-conservation} and~\ref{thm:invariant-conservation} are well preserved even in the presence of external potentials. 
These observations collectively demonstrate the effectiveness and efficiency of solution-variation-based adaptive time-stepping strategy.

\begin{example}[Influence of the Poisson parameter]\label{exm:e5}
To further investigate the effect of the self-consistent Poisson interaction on the wave dynamics, we consider the following parameterized Schr\"{o}dinger-Poisson model with homogeneous Dirichlet boundary conditions:
    $$
        \begin{cases}
          \mrm{i}u_t+\lambda\Delta u=\phi u, 
                &\qquad \text{in } \Omega \times (0, T], \\
          \Delta\phi=\mu|u|^2, 
                &\qquad \text{in } \Omega \times (0, T], \\
          u=0,\quad \phi=0, 
                &\qquad \text{on } \partial\Omega \times (0, T].
        \end{cases}
    $$
Here, the Poisson coupling parameter $\mu\in\mathbb{R}$ governs the strength and sign of the self-consistent Poisson interaction. We take the computational domain $\Omega=(0,5)^2$, the number of spatial grids $M=50$, the final time $T=14$, and $\lambda=\frac{1}{2}$. The initial condition is the Gaussian profile
	$$
        u_0(x,y)=2e^{-2\big((x-2.5)^2+(y-2.5)^2\big)},
    $$
which represents a strongly localized Gaussian wave packet centered at $(2.5,2.5)$. Two cases are considered, namely $\mu=3$ and $\mu=-3$. For the adaptive computations, we employ the solution-variation-based adaptive time-stepping strategy described in Algorithm~\ref{alg:adaptive}, with parameters $\alpha=0.9$, $\gamma_{\max}=2$, $\tau_{\min}=2\times 10^{-3}$, and $\tau_{\max}=2\times 10^{-2}$, where $\mathrm{Tol}=7\times 10^{-3}$ for $\mu=3$ and $\mathrm{Tol}=1.9\times 10^{-2}$ for $\mu=-3$.
\end{example}

\begin{figure}[!htbp]
    \centering
    \includegraphics[scale=0.8]{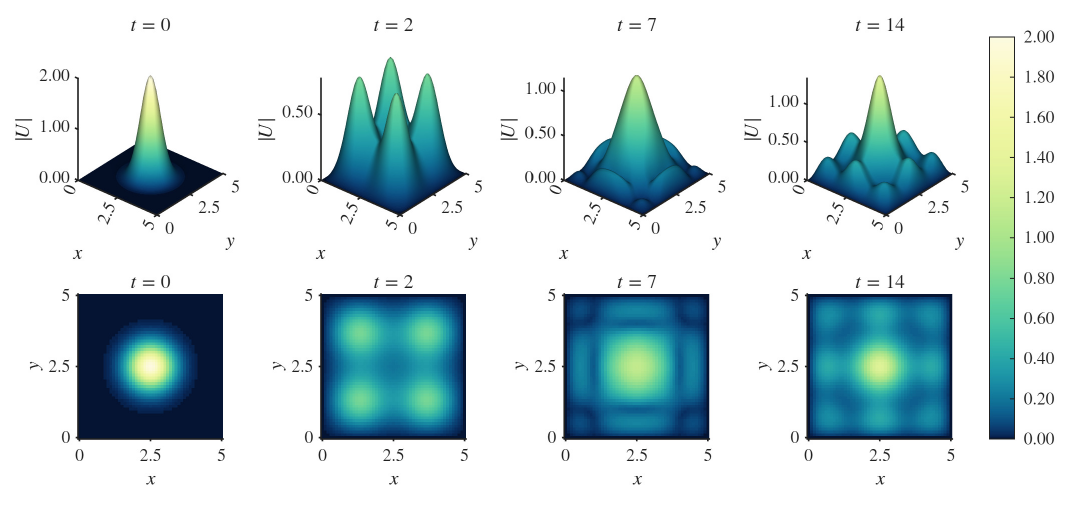}
    \setlength{\abovecaptionskip}{0.0cm}
    \setlength{\belowcaptionskip}{0.0cm}
    \caption{Snapshots of $|U|$ at $t=0,2,7,14$ for $\mu=3$: 3D views (top) and top views (bottom).}
    \label{fig:simulation2-mu-pos}
\end{figure}

\begin{figure}[!htbp]
    \centering
    \includegraphics[scale=0.8]{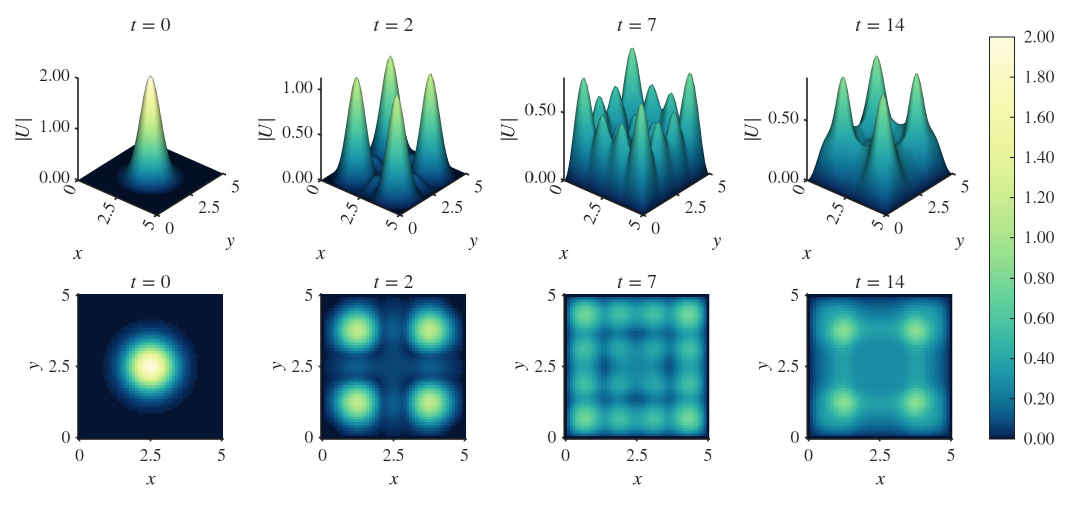}
    \setlength{\abovecaptionskip}{0.0cm}
    \setlength{\belowcaptionskip}{0.0cm}
    \caption{Snapshots of $|U|$ at $t=0,2,7,14$ for $\mu=-3$: 3D views (top) and top views (bottom).}
    \label{fig:simulation2-mu-neg}
\end{figure}

Figs.~\ref{fig:simulation2-mu-pos}--\ref{fig:simulation2-mu-neg} display the evolution of $|U|$ at $t=0,2,7,14$ for $\mu=3$ and $\mu=-3$, respectively. In both cases, the initially localized wave packet first spreads and develops off-center structures. At later times, however, distinct spatial patterns emerge. In the attractive case $\mu=3$, the solution develops a stronger central concentration, whereas in the repulsive case $\mu=-3$, a distinct multi-peak structure forms in the surroundings. This indicates that the sign of $\mu$ significantly influences the wave dynamics, consistent with the behavior reported in \cite{ZD2011}.
   
\begin{figure}[!htb]
    \centering
    \includegraphics[scale=0.65]{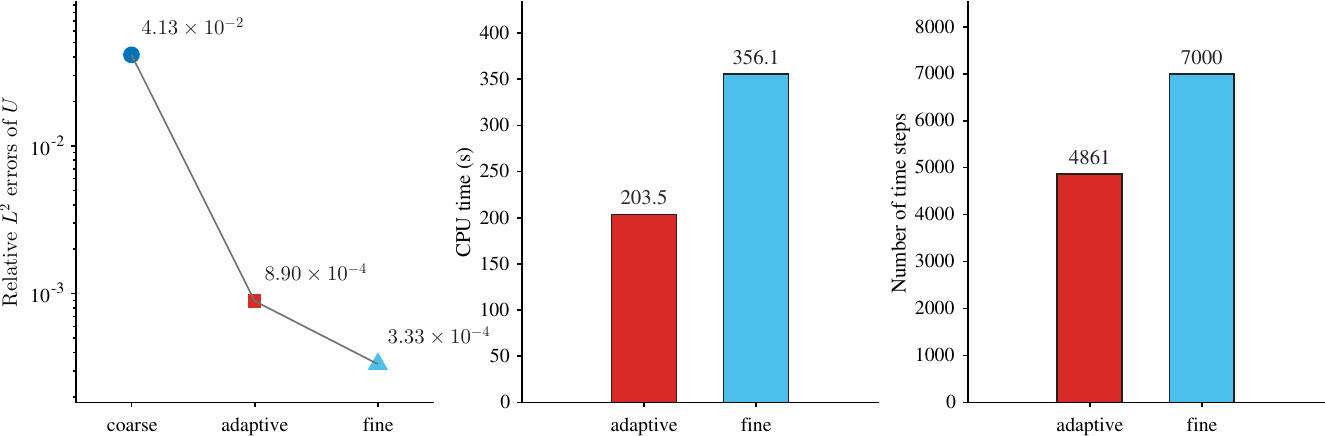}
    \setlength{\abovecaptionskip}{0.0cm}
    \setlength{\belowcaptionskip}{0.0cm}
    \caption{Comparison of the uniform and adaptive time-stepping strategies for $\mu=3$: relative $L^2$ errors of $U$ at $T=14$ (left), CPU times (middle), and total numbers of time steps (right).}
    \label{fig:simulation2-mu-pos-adaptive}
\end{figure}

\begin{figure}[!htb]
    \centering
    \includegraphics[scale=0.65]{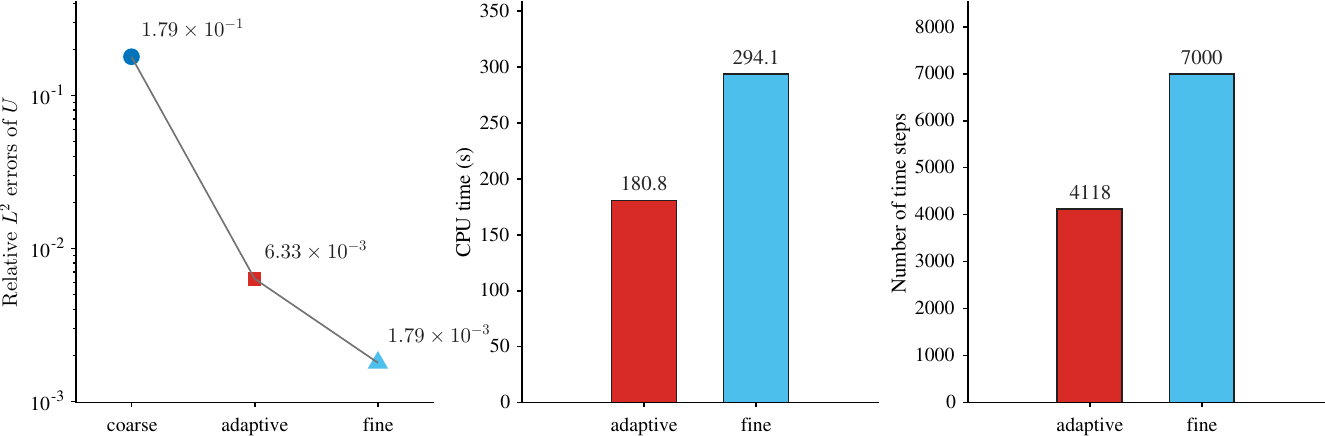}
    \setlength{\abovecaptionskip}{0.0cm}
    \setlength{\belowcaptionskip}{0.0cm}
    \caption{Comparison of the uniform and adaptive time-stepping strategies for $\mu=-3$: relative $L^2$ errors of $U$ at $T=14$ (left), CPU times (middle), and total numbers of time steps (right).}
    \label{fig:simulation2-mu-neg-adaptive}
\end{figure}

\begin{figure}[!htb]
    \centering
    \includegraphics[scale=0.8]{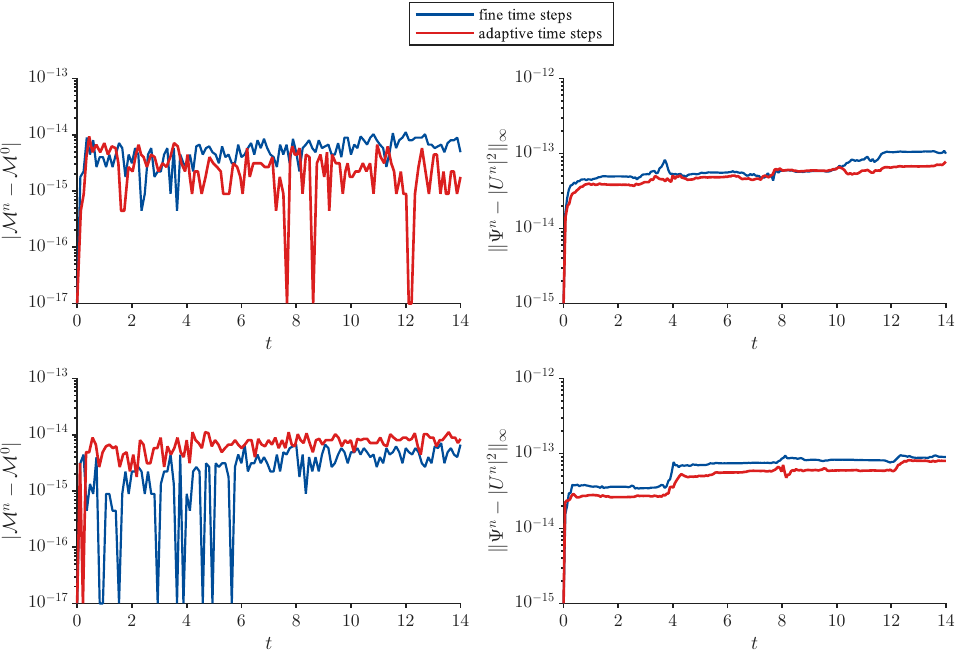}
    \setlength{\abovecaptionskip}{0.0cm}
    \setlength{\belowcaptionskip}{0.0cm}
    \caption{Discrete mass errors and density compatibility errors up to $T=14$: $\mu=3$ (top) and $\mu=-3$  (bottom).}
    \label{fig:simulation2-conservation}
\end{figure}

Next, we re-evaluate the performance of the adaptive time-stepping strategy described
in Algorithm~\ref{alg:adaptive}. The adaptive results for the two cases are presented separately in Figs.~\ref{fig:simulation2-mu-pos-adaptive} and~\ref{fig:simulation2-mu-neg-adaptive}, including the relative $L^2$ errors of $U$ at $T=14$, the CPU times, and the total numbers of time steps.
As seen, for both $\mu=3$ and $\mu=-3$, the adaptive algorithm yields a relative $L^2$-norm error of the same order as that obtained using a fine uniform time step, while requiring substantially less computational effort. In particular, the CPU time is reduced by approximately $43\%$ for $\mu=3$ and $39\%$ for $\mu=-3$. Moreover, the total numbers of time steps are reduced by approximately $31\%$ and $41\%$, respectively. In addition, the discrete conservation properties are verified in Fig.~\ref{fig:simulation2-conservation}. The  results show that both the discrete mass error $|\mal{M}^n-\mal{M}^0|$ and the maximum-norm density compatibility error $\|\Psi^n-|U^n|^2\|_{\infty}$ remain close to the round-off level throughout the simulations for both $\mu=3$ and $\mu=-3$. 
These results further demonstrate the reliability and high efficiency of the proposed adaptive time-stepping LRCD scheme for long-term simulations involving different Poisson interactions.
    
\section{Conclusions}\label{sec:conclu}
In this paper, we develop a novel variable-step LRCD scheme for the two-dimensional Schr\"{o}dinger--Poisson system. By introducing an auxiliary relaxation variable governed by an evolution equation and and adopting a time-staggered mesh framework, the proposed variable-step scheme achieves linearization and complete decoupling. Consequently, the wave function, Poisson potential, and auxiliary variable can be computed sequentially at each time level, thereby avoiding the need for fully implicit schemes that require solving complicated nonlinear algebraic systems, while maintaining favorable numerical stability. Notably, the use of variable time steps renders long-term simulations feasible and computationally efficient, based on the reliable solution-variation-based adaptive time-stepping strategy developed in Algorithm \ref{alg:adaptive}. We proved that the new scheme is uniquely solvable and preserves discrete mass conservation as well as pointwise density compatibility exactly. In addition, the scheme achieves fourth-order accuracy in space and second-order accuracy in time. 

To establish a rigorous convergence analysis on general nonuniform temporal grids, we introduce an auxiliary cut-off error system and develop variable-step operator estimates tailored to the staggered temporal discretization. More importantly, we establish, for the first time, unconditional and optimal-order convergence results for the physical variables in the discrete $L^{\infty}$-norms. Numerical experiments corroborated the theoretical findings and demonstrated the accuracy, computational efficiency, conservation properties, and long-term stability of the proposed scheme under variable time-stepping strategies.
The present relaxation approach and analysis framework can also be extended to more general nonlinear Schr\"{o}dinger-type equations, including three-dimensional problems, as well as to other type of spatial discretizations such as finite element and spectral methods.

	\section*{Declarations}
	\begin{itemize}
		\item \textbf{Funding}~  This work was supported in part by the National Natural Science Foundation of China (No. 12131014), by the Shandong Provincial Natural Science Foundation (No. ZR2024MA023), and by the Shandong Provincial Key Laboratory of Stochastic System Control and Scientific Computing.
		\item  \textbf{Data Availability}~  Data will be made available on request.
		\item \textbf{Conflict of interest}~  The authors declare no competing interests.
        \item \textbf{Author Contributions}~Y. Lin: Methodology, Formal analysis, Software, Writing- Original draft. H. Fu: Conceptualization, Supervision, Methodology, Writing- Reviewing and Editing, Funding acquisition.
	\end{itemize}

\bibliographystyle{elsarticle-num}
\bibliography{Ref_NLSP.bib}
\end{document}